\documentclass{article}
\usepackage[english]{babel}

\usepackage[a4paper,top=2cm,bottom=2cm,left=3cm,right=3cm,marginparwidth=1.75cm]{geometry}

\usepackage{amsmath,amsthm}
\usepackage{amssymb,bbm}
\usepackage{graphicx}
\usepackage{xcolor}
\usepackage[colorlinks=true, allcolors=blue]{hyperref}
\usepackage[nameinlink,capitalise]{cleveref}
\usepackage{multicol}
\usepackage{enumitem}
\usepackage{caption}
\usepackage{listings}

\newtheorem{thm}{Theorem}
\newtheorem{prop}[thm]{Proposition}

\theoremstyle{definition}
\newtheorem{definition}[thm]{Definition}

\newtheorem{rmk}[thm]{Remark}

\newtheorem{ex}[thm]{Example}
\newtheorem{obs}[thm]{Observation}

\title{Improved Constructions for Ramsey Multiplicities}
\author{Chaim Even-Zohar\thanks{Department of Mathematics, Technion, Haifa, Israel, \href{mailto:chaime@technion.ac.il}{\texttt{chaime@technion.ac.il}}} \and Noam Feinstein\thanks{Department of Mathematics, Technion, Haifa, Israel, \href{mailto:fma@campus.technion.ac.il}{\texttt{fma@campus.technion.ac.il}}}}
\date{January 27, 2026}

\begin{document}

\maketitle

\begin{abstract}
The Ramsey multiplicity $c_t$ is the limit as $n$ tends to infinity of the smallest possible number of monochromatic $t$-cliques in a red/blue edge-coloring of the complete graph $K_n$, normalized by $\binom{n}{t}$. Disproving a conjecture by Erdős (1962), Thomason (1989) showed that $c_4$ is smaller than $\frac{1}{32}$, the value obtained from a random graph $G(n,\frac12)$, but the exact value remains unknown. A~recent work by Parczyk et al.~(2024) has used local search heuristics on Cayley graphs, and with considerable computational effort has given the so-far best known upper bound on~$c_4$, and also on~$c_5$. Introducing new methods and ideas, we provide randomized constructions that improve these bounds, showing $c_4 < 0.030139$ and $c_5 < 0.001652$. Our constructions are more structured, symmetric, and human-friendly than the previous ones. They suggest that human insight can lead to more effective constructions than those achieved by large-scale computational searches alone, opening the way to further progress on this longstanding problem and related questions.
\end{abstract}

\section{Introduction}

It is a remarkable phenomenon in extremal combinatorics that basic simple questions may have surprisingly complex answers, where establishing optimal instances might require extensive search or involved analysis. Perhaps one of the most classical and striking examples is the \emph{Ramsey multiplicity problem}, where one seeks to minimize the amount of monochromatic cliques in an edge-colored graph. Despite half a century of research, even the small case of 4-cliques is still unknown, without even a conjectured answer. It appears that new ideas are still required, both to search for better constructions and to understand how close they are to optimal. In this work we revisit this longstanding and intriguing problem, and explore new approaches that advance its understanding.

We start by describing the classical Ramsey multiplicity problem. The basic phenomenon in Ramsey theory is that for every natural number~$t$, a large enough graph contains either a clique on $t$ vertices or an anticlique on $t$ vertices. The Ramsey multiplicity problem examines a quantitative version of this phenomenon. It asks, asymptotically as $n \to \infty$, how few $t$-cliques and $t$-anticliques an $n$-vertex graph can have. More formally, denote by $\#K_t(G)$ the number of cliques of size~$t$ in a graph $G$ with $|G| = n$ vertices for $n \geq t$, and define for every $t \in \mathbb{N}$ the \emph{Ramsey multiplicity} constant of order~$t$:
$$ c_t \;=\; \lim_{n\to\infty} \frac{\min  \left\{\#K_t(G) + \#K_t(\overline{G}) : |G| = n \right\}}{\binom{n}{t}} $$
This limit can be shown to exist by monotonicity in~$n$ of the normalized minimum, which follows from a standard averaging argument. 

Determining the constant $c_t$, both for particular values of $t$ and asymptotically as $t$ tends to infinity, is a much-studied question in extremal combinatorics, which goes back to Erd\H{o}s~\cite{erdos1962number, giraud1979probleme, evans1981number,  thomason1982finite, thomason1989disproof, franek19932, jagger1996multiplicities, thomason1997graph, franek2002erdHos, wolf2010minimum, sperfeld2011minimal, deza2012conjecture, conlon2012ramsey, niess2012counting, vaughan2013flagmatic, even2015note, grzesik2022tripartite, parczyk2024new}. 
Expected counts of cliques in the uniform random graph $G(n,\tfrac12)$, where each edge is included independently with probability $\tfrac{1}{2}$, provide an upper bound of \mbox{$c_t \leq 2^{1-\binom{t}{2}}$}. Goodman determined $\min  \left\{\#K_3(G) + \#K_3(\overline{G}) : |G| = n \right\}$ for all~$n$ \cite{goodman1959sets}, which implied $c_3 \geq \tfrac14$, so the random upper bound is tight for~$t = 3$. This result led Erd\H{o}s~\cite{erdos1962number} to ask whether the same equality $c_t = 2^{1-\binom{t}{2}}$ holds for all~$t \geq 3$. This was disproved by Thomason \cite{thomason1989disproof}, who constructed particular graphs for all $t \geq 4$ that provide counterexamples with smaller Ramsey multiplicities, just by duplicating every vertex many times. For large $t$, it remains unknown whether the ratio $c_t /2^{1-\binom{t}{2}}$ approaches a positive constant, as suggested by Thomason's construction, or decays to zero as conjectured by R\"odl~\cite{franek19932}, potentially as rapidly as $\exp(-\Omega(t^2))$, as is consistent with the best known lower bound by Conlon~\cite{conlon2012ramsey}.

Considerable effort has been devoted to Ramsey multiplicity constants of small orders, and in particular to the simplest unresolved instance~$c_4$. The so far best known bounds on $c_4$ and $c_5$ have been:
\begin{align*}
0.02961\phantom{0} \;&<\; c_4 \;<\; 0.030143 \\
0.001524 \;&<\; c_5 \;<\; 0.001708
\end{align*}
The upper bounds were improved roughly once a decade by various researchers~\cite{thomason1989disproof, thomason1997graph, franek2002erdHos, even2015note, parczyk2024new}, all describing explicit constructions whose discovery involved computer-assisted search over Cayley graphs. The lower bounds were gradually improved as well, where the best known bounds in~\cite{grzesik2022tripartite,parczyk2024new} have been established using the machinery of flag algebras due to Razborov~\cite{razborov2007flag}. In this paper, we present the following improved upper bounds.

\begin{thm} 
\label{main}
$c_4 \;\leq\; c_4(W_{3072})\;\approx\; 0.030138878$
\end{thm}

The notation $c_t(W)$ for a \emph{weighted graph} $W$ is defined in \cref{buildingblocks}, and $W_{3072}$ is described in \cref{sec:config-splittings}. This upper bound is an algebraic number obtained by minimizing a specific bivariate polynomial with rational coefficients.

While the main focus of this work is the classical $c_4$ case, we believe that our insights may lead to better upper bounds on $c_t$ for $t>4$. This is demonstrated by the following upper bound on~$c_5$, derived by a straightforward adaptation of the methods used for~$c_4$, illustrating their effectiveness and potential. Quantitatively, this improvement is comparable to the gap between the current lower and upper bounds, and is significantly larger than the previous improvement of~$c_5$.

\begin{thm} 
\label{main5}
$c_5 \;\leq\; c_5(W'_{1024}) \;\approx\; 0.001651587$
\end{thm}

The approach of this work combines computational and human analysis in an iterative process that, in some sense, goes beyond common practice in comparable computer-based searches. Over several iterations, we analyze the computer-generated, seemingly unstructured constructions to uncover underlying structure, and use the resulting insights to refine the search space and guide subsequent computer experiments. The final constructions used in Theorems \ref{main} and \ref{main5} are not overly detailed, making them human-readable and capable of articulating the ideas and insights developed along the way.

We highlight several key elements of this investigation.
We start from the computer-assisted work on the Ramsey 4-multiplicity by Parczyk et~al.~\cite{parczyk2024new}, who produced random-seeming Cayley graphs on large groups. We first reveal that these graphs are actually very close to \emph{tensor products of small graphs}, which makes them surprisingly similar to previous best constructions for the problem. Building on this insight, it is much easier to discover improved graphs with lower 4-multiplicity via a \emph{greedy algorithm}. An examination of those leads us to broaden the search to the relaxed setting of \emph{weighted Cayley graphs}. The latter yield upper bounds on~$c_4$ using \emph{randomness} in the spirit of Erd\H{o}s's original suggestion, while incorporated in well-suited structures. We carefully analyze the best weighted Cayley graph obtained from an additional computer search, and uncover that it can be described as arising by \emph{splitting the weights} of the previous one, according to certain heuristic principles. This understanding allows us to narrow the search to a \emph{discrete} set of $24$ constructions which cover all relevant splitting schemes, one of which produces \cref{main}.

The discovery of this construction would be quite remarkable if the bound turns out to be tight. Unlike some of the previous best bounds, it does exhaust a certain search scope, and thus may have the potential for being optimal. In this context, we note that all previous best constructions for the $c_4$ problem are variants of a certain tensor product, which is present in our construction as well, though arising from different approaches. Indeed, the authors of \cite[Section~5]{parczyk2024new} note that a deeper understanding of their Cayley graph would be extremely interesting, and could shed new light not only on the $c_4$ problem but also on potential generalizations, including $c_t$ for higher~$t$. Our improvement for $c_5$ provides a preliminary indication in this direction as well. We further discuss the significance and potential of our construction in \cref{discussion} below.

\medskip
\noindent
\textbf{Computations.}
The computational components of this work were carried out using relatively naive implementations in Python and SageMath. We did not attempt to push the computations to their limits or to optimize the code. All search tasks were performed within the capabilities of an ordinary laptop, which proved sufficient for our purposes at the various stages of the project. A short piece of code verifying Theorem~\ref{main} is provided in the appendix to this paper.

\medskip
\noindent
\textbf{Related Problems.}
There has been considerable research on generalizations and questions related to the Ramsey multiplicity problem, to which our work may be relevant. These include: \emph{multicolored} versions of the Ramsey multiplicity problem; the notion of a \emph{common graph} concerning monochromatic copies of other graphs rather than cliques; questions of \emph{inducibility} seeking for the maximum number of induced copies of a given graph; \emph{off-diagonal} variants of the Ramsey multiplicity problem taking cliques and anticliques with different sizes, or different coefficients, or minimizing $r$-anticliques while bounding $t$-cliques, or forbidding them altogether -- the latter Tur\'an-type question was posed by Erd\H{o}s in the same paper that introduced the multiplicity question~\cite{erdos1962number}. We refer the reader to \cref{ind} and to the final discussion section for further details and references concerning these related problems.

\medskip
\noindent
\textbf{Paper Outline.}
Most of the paper is devoted to the construction proving \Cref{main}, presented in several steps following the process of its discovery. In \cref{buildingblocks}, we present some basic graph operations and other ingredients used throughout the paper. \cref{sec:structure-ppss} contains our analysis of the tensorial structure of the construction by Parczyk et~al.~\cite{parczyk2024new}, which lets us discover some improved upper bounds on~$c_4$. In \cref{fox}, we firstly use weighted Cayley graphs to derive further improvements. In \cref{sec:analysis-splittings}, we carefully analyze the best construction obtained in the previous section, and give a heuristic explanation of why it works. Then, in \cref{sec:config-splittings} we use this understanding to plan a focused search on larger weighted graphs, which leads to the construction of \cref{main}. In \cref{sec:5-mult}, using our insights obtained in this process, we considerably improve the upper bound on~$c_5$, proving \cref{main5}. The final \cref{discussion} contains a broader discussion of the problem, our results, and potential future directions.

\medskip
\noindent
\textbf{AI Statement.}
This paper is the MSc thesis of NF, completed under the supervision of CE at the Technion -- Israel Institute of Technology, and submitted in January 2026 \cite{noam-thesis}. The mathematical content and computer code reported in this paper are entirely the work of the authors and were developed without assistance from large language models. 

\medskip
\noindent
\textbf{Acknowledgements.}
CE received support from ISF (2379/25) during part of this work.

\section{Building Blocks}

\label{buildingblocks}

In this section we review various graph operations and construction methods, which are the main ingredients in upper-bounding the Ramsey multiplicity. 

As usual, denote by $K_n$
the \emph{$n$-clique}, which is the complete graph with $n$ vertices, and let $A_n = \overline{K_n}$ be the \emph{$n$-anticlique}, where in general $\overline{G}$ denotes the complement of a graph~$G$. Unless stated otherwise, $K_n$~and $A_n$ do not contain \emph{loops}, which are self-edges $v \sim v$ at some vertex $v \in V(G)$. For even~$n$, denote by $M_n$ a perfect matching graph on~$n$ vertices. 

\subsection{Blow-ups and Tensor Products}

There are many different notions of product operations on graphs. The following two operations were introduced in Thomason's work on this problem~\cite{thomason1989disproof, thomason1997graph}, see also~\cite{chung1991quasi}.

\begin{definition}
Given a graph $G$, the \emph{$m$-fold blow-up} of $G$ is a graph whose vertices are given by the set $V(G) \times \{1,...,m\}$ and edges are given by $(g,i) \sim (g',i') \iff g \sim g'$.
\end{definition}

\begin{definition}
Given two graphs $G$ and $H$, their \emph{tensor product} $G \otimes H$ is a graph whose vertices are $V(G) \times V(H)$ and edges are given by 
$$ (g,h) \sim (g',h') \iff (g \sim g' \;and \;h \nsim h')\; or \;(g \nsim g'\; and \;h \sim h') $$
\end{definition}

\begin{rmk}
The $m$-fold blow-up of a graph $G$ is the same as $G \otimes A_{m}$. If $G$ is allowed to contain a loop $v \sim v$ at some vertex $v \in V(G)$, then in the blow-up $G \otimes A_m$ the vertices $\{(v,i)\}_{1 \leq i \leq m}$ form an $m$-clique, and there is a loop at every vertex~$(v,i)$.
\end{rmk}

\begin{rmk}
The term tensor product is used because the adjacency matrix of $G \otimes H$, with entries $\{\pm 1\}$, is the tensor product of the adjacency matrices of $G$ and~$H$.
\end{rmk}

By taking an increasing sequence of $m$-fold blow-ups of one given finite graph~$G$, possibly with loops, we obtain an upper bound on the Ramsey multiplicity. We use the following notation.

\begin{definition}
\label{limiting}
The \emph{limiting Ramsey multiplicity} of order $t \in \mathbb{N}$ of a finite graph $G$ is
$$ c_t(G) \;=\; \lim_{m\to\infty} \frac{\#K_t(G \otimes A_m)+\#K_t(\overline{G\otimes A_m})}{\binom{|G| \cdot m}{t}} $$
\end{definition}

It is straightforward to see that this limit exists for every finite $t$ and $G$, and upper-bounds the Ramsey multiplicity: $c_t \leq c_t(G)$ \cite[Lemma~1]{thomason1989disproof}. This fact allows us to deduce upper bounds on $c_t$ from objects with a finite description. 

The limiting Ramsey multiplicity of a tensor product $c_t(G \otimes H)$ turns out to be quite accessible. It essentially only depends on $\{\#T(G)\}$ and $\{\#T(H)\}$, the quantities of all $t$-vertex subgraphs $T$ in $G$ and~$H$, via convolution over the group $\mathbb{Z}_2^{E(K_t)}$~\cite[Lemma~2]{thomason1997graph}. This fact is beneficial both computationally and analytically. Moreover, tensor products give surprisingly good constructions for upper-bounding the Ramsey multiplicities~$c_t$.

Indeed, the original constructions provided by Thomason~\cite{thomason1989disproof} to upper bound $c_t$ turned out to use tensor products of the form
$T_t = K_4 \otimes M_4^{\otimes t-1}$ for $t \geq 4$, and in the case of $t=4$, Thomason found better constructions using a subgraph of $T_4$. Later, Thomason~\cite{thomason1997graph} showed that $K_4\otimes M_4 \otimes K_3 \otimes K_3$ gives a similar bound and $K_4\otimes M_4 \otimes \overline{(K_3 \otimes K_3 \otimes A_2)}$ yields an even better bound of $c_4 \leq 0.030294$. Thomason's constructions were found with the aid of a computer, by calculating the asymptotic Fourier transforms of $\{\#T(G \otimes A_m) : |T|=4\}$ as $m \to \infty$ for many graphs $G$ with up to $24$ vertices, and then efficiently checking the order-$4$ Ramsey multiplicity of tensor products of up to $6$ graphs from the list. 

In the case $t=5$, using the $192$-vertex tensor product $K_3 \otimes M_4 \otimes M_4 \otimes M_4$ he established $c_5 \leq 0.001720$, improving on $c_5(T_5) \approx 0.001769$. The best known upper bounds on $c_6$, $c_7$ and $c_8$ were established in~\cite{franek2002erdHos, deza2012conjecture} (building on ideas from \cite{franek19932}), using other constructions, which are however close to tensor products~\cite[see discussion]{even2015note}. For general $t \geq 6$, the best known uniform upper bound is obtained from Thomason's construction, $c_t(T_t) \leq 0.835 \cdot 2^{1-{\scriptscriptstyle \binom{t}{2}}}$ \cite{jagger1996multiplicities}.

\begin{rmk}
\label{rmk:nested}
Even-Zohar and Linial~\cite{even2015note} conducted a broader search similar to Thomason's, which also included \emph{compositions} of graphs, due to Pippenger and Golumbic~\cite{pippenger1975inducibility}. The composition $G \odot H$ is a graph on $V(G) \times V(H)$ with an edge $(g,h) \sim (g',h')$ if $g \sim g'$ or $(g=g'$ and $h \sim h')$. In these terms, Thomason's best upper bound on $c_4$ was obtained from $K_4\otimes M_4 \otimes ((K_3 \otimes K_3 )\odot K_2)$. It turned out that the graph $K_4\otimes M_4 \otimes ((K_3 \otimes K_3) \odot (K_3 \otimes K_3 ))$ improves this bound, which led to $c_4 \leq 0.030285$, obtained from the iterated composition $K_4\otimes M_4 \otimes (K_3 \otimes K_3)^{\odot k}$, see~\cite{even2015note}.
\end{rmk}

\subsection{Weighted Graphs}

\label{sec-weighted}

When we use the $m$-fold blow-up of a graph $G$, removing or adding one edge to $G$ corresponds to changing $m^2$ edges in the blow-up $G\otimes A_m$, or $\tbinom{m}{2}$ for changing a loop in~$G$. This leads to the question whether one can do better by changing only \emph{some} of these $m^2$ edges. One way to do this is by changing a \emph{random} subset of them, each one independently with probability $p$, for some $p \in [0,1]$. Then, with high probability, the number of $t$-cliques and $t$-anticliques is close to its expected value, which depends on~$p$ and may be lower. This idea let Thomason~\cite[Section~8]{thomason1997graph} show a very small unspecified improvement on $c_4$. The improved constructions in this work elaborate on this idea as well, and we formulate it as follows.

\begin{definition}
\label{def-weighted-graph}
A \emph{weighted graph} is a pair $W = (V,p)$ where $V$ is a finite set of vertices, and the \emph{weight function} $p:V^2 \to [0,1]$ is symmetric, meaning $p(u,v) = p(v,u)$ for all $u,v \in V$. 
\end{definition}

Let $W = (V,p)$ be a weighted graph.
Instead of using blow-up as in regular graphs, here we consider a \emph{random graph} $W_m$ for some $m \in \mathbb{N}$. The vertices of $W_m$ are $V \times \{1,2,..,m\}$ and there is an edge between $(u,i)$ and $(v,j)$ with probability $p(u,v)$, where different edges are independent. Now, the number of $t$-cliques $\#K_t(W_m)$ is a random variable, and Definition~\ref{limiting} extends as follows.

\begin{definition}
\label{limiting-weighted}
The \emph{limiting Ramsey multiplicity} of order $t$ of a weighted graph $W = (V,p)$ is 
$$c_t(W) \;=\;  \lim_{m\to\infty} \frac{\mathbb{E}\left[\#K_t(W_m)+\#K_t(\overline{W_m})\right]}{\binom{|V| \cdot m}{t}} $$
\end{definition}

It is straightforward that this limit is some polynomial in the probabilities $\{p(u,v)\}$, and that this definition coincides with the unweighted case if all $p(u,v) \in \{0,1\}$. A standard first-moment argument shows that $c_t \leq c_t(W)$, by taking a sequence of instances of the random graphs~$W_m$, such that for each $m \in \mathbb{N}$ the number of cliques and anticliques is not greater than the expected value in the above definition.

\begin{rmk}
The above notion of weighted graph fits in the more general framework of graph limits, called \emph{graphons}~\cite{lovasz2012large}, which are symmetric weight functions defined on a continuous domain $p : [0,1]^2 \to [0,1]$. Our weighted graphs correspond to step functions on $\tfrac{1}{|V|} \times \tfrac{1}{|V|}$ squares, which are dense in graphons. The Ramsey multiplicity problem may be equivalently stated and studied as a problem on graphons, but for our purposes we do not need this viewpoint. 
\end{rmk}

\subsection{Local Search on Cayley Graphs}

At the end of Thomason's paper~\cite{thomason1989disproof}, he mentions a \emph{greedy algorithm} as another method he used in order to improve the upper bound on \(c_4\). The idea is to slightly modify a given graph $G$, by adding or removing an edge, and then checking whether $c_4(G)$ decreases and by how much. One may iterate this and change edges to reduce $c_4(G)$, until a local minimum is reached. Such \emph{local search methods} are often useful in optimization problems in general, and lend themselves to many variations depending on implementation details or conceptual approaches.

It is common in explicit Ramsey constructions that optimal instances turn out to exhibit many symmetries, and can often be described as strongly regular graphs or Cayley graphs. Also for Ramsey multiplicity, the search over tensor products by Thomason~\cite{thomason1997graph} included all Cayley graphs up to some number of vertices. The best constructions so far, giving upper bounds on the order-4 Ramsey multiplicities have been obtained by Parczyk et al.~\cite{parczyk2024new} using local search in the domain of Cayley graphs. We now recall the definition.

\begin{definition}
Let $\Gamma$ be a group, and let $S \subseteq \Gamma$ be a symmetric set, meaning $g \in S \Rightarrow g^{-1} \in S$. The \emph{Cayley graph} $C(\Gamma,S)$ on the group $\Gamma$ with generating set $S$, is a graph with vertex set $\Gamma$ and an edge between two vertices $g_1$ and $g_2$ if and only if $g_1g_2^{-1} \in S$. 
\end{definition}

\begin{ex}
\label{m4}
The matching with $4$ vertices is given by the following Cayley graph:
$$ M_4 \;\simeq\; C\left(\mathbb{Z}_2^2, \{(1,1)\}\right) $$
\end{ex}

The bounds by Parczyk et al.~\cite{parczyk2024new} were found by local search heuristics such as Simulated Annealing and Tabu Search, applied to the space of all Cayley graphs on certain groups, such as $\mathbb{Z}_2^{n} \times \mathbb{Z}_3^m$. They started from a random subset of generators $S \subset \Gamma$, and at each step of the search selected a generator $g \in \Gamma$ to be added or removed from~$S$, based on the search heuristic and its specific parameters. They report that Cayley graphs of order $3 \cdot 2^n$ seemed to outperform Cayley graphs of other orders. These searches yielded graphs with $192$ and $768$ vertices, having the so-far lowest known $c_4(G)$, which will be described in detail in Section~\ref{sec:structure-ppss} below.

In this work, we introduce a weighted version of Cayley graphs, in a similar sense to the general weighted graphs in \cref{sec-weighted} above. 

\begin{definition}
\label{def-weighted-cayley}
A \emph{weighted Cayley graph} is a pair $W = (\Gamma,p)$, where $\Gamma$ is a group and $p$ is a weight function $p:\Gamma \longrightarrow [0,1]$ such that $p(g)=p(g^{-1})$ for all $g \in \Gamma$. 
\end{definition}

We regard a weighted Cayley graph $(\Gamma, p)$ as a weighted graph $(\Gamma,\Tilde{p})$ in the sense of Definition~\ref{def-weighted-graph}, where $\Tilde{p}(g_1,g_2) = p(g_1g_2^{-1})$. We note that the above definitions allow for loops, in the sense that the generating set $S$ may contain the identity element $1$ of $\Gamma$, and it is possible that $p(1) > 0$ in a weighted Cayley graph. 

In order to find new weighted constructions, we used continuous variants of the local search algorithms mentioned before, specifically a basic greedy search over weighted Cayley graphs which is described in \cref{fox} below.

\section{Approximate Tensorial Structures}
\label{sec:structure-ppss}

We now begin to describe the process leading to the improved construction that gives the new upper bound on the Ramsey multiplicity $c_4$ in~\cref{main}.

Our starting point was the graphs discovered by Parczyk et~al., as described in their paper \cite{parczyk2024new}, which provided the so-far best known upper bounds using blow-up as in \Cref{limiting}. These graphs were obtained by considerable computational effort employing various advanced local search methods on the set $S$ of generators in Cayley graphs of the form $C(\mathbb{Z}_2^k \times \mathbb{Z}_3,S)$. Parczyk et~al.~\cite{ppss-private} kindly shared with us two sets of generators, $S_{192}$ and $S_{768}$, for two Cayley graphs: 
\begin{itemize}
\item 
$G_{192} = C(\mathbb{Z}_2^6 \times \mathbb{Z}_3,S_{192})$ which yields
$$c_4 \;\leq\; \tfrac{214235}{192^3} \;<\; 0.030269$$
already improving upon the previously best-known bound 
$$c_4 \;\leq\; \tfrac{1411}{46592} \;<\; 0.030285$$ 
by Even-Zohar and Linial~\cite{even2015note}.
\item 
$G_{768} = C(\mathbb{Z}_2^8 \times \mathbb{Z}_3,S_{768})$ which yields 
$$c_4\; \leq \;\tfrac{13655163}{768^3} \;<\; 0.030145 $$ 
reported in~\cite{parczyk2024new}. It has been noted in an updated recent new version of their paper that by switching edges in $G_{768}$, B.~McKay has been able to lower this bound to 
$$c_4 \;\leq\; \tfrac{ 10486266368}{768^4} \;< \;0.030143$$
This has been the best-known upper bound on $c_4$ so far.
\end{itemize}

In order to learn and generalize these constructions, we explored different ways to represent them. At first glance, the two sets of generators $S_{192}$ and $S_{768}$ seemed quite arbitrary and unstructured. We nevertheless tried to find some hidden structure in them. It was beneficial to start with the smaller set $S_{192}$ even though it did not give the best bound. Since the group in the definition of $G_{192}$ contains the factor~$\mathbb{Z}_2^6$, it has a vast number of automorphisms. Every invertible $6 \times 6$ matrix over $\mathbb{Z}_2$ can be applied to the set of generators $S_{192}$ to result in an isomorphic graph. A~priori, this yields up to ${\sim}2^{34}$ representations, and one cannot manually examine each one of them. 

Inspired by the previous tensor-product constructions going back to Thomason, we looked for a linear transformation on $\mathbb{Z}_2^6$ which would take either $S_{192}$ or its complement to an equivalent set that generates a tensor product of small graphs. Using a computer, we randomly generated many such transformations, and for each one we checked whether the resulting graph contained a small graph such as $K_4$ as a factor in a tensor product. After iterating computer experiments of this kind, we realized that one has to settle for an ``approximate'' factor, such that the graph differs from a tensor product by switching a small number of edges. Eventually, we ended up with the following representation of $G_{192}$ as a tensor product with four factors minus three generators.

\begin{obs}
\label{g192}
The graph $G_{192}$ discovered by Parczyk et al.~\cite{parczyk2024new} has the following isomorphic representation:
$$ G_{192} \;\simeq\; C(\mathbb{Z}_2^6 \times \mathbb{Z}_3, S'_{192}) \;\;\;\;\text{where} \;\;\;\; S_{192}' \;=\; S_{192}'' \setminus \{x_1,x_2,x_3\} $$
where $S_{192}''$ generates the graph
$$ H_0 \;=\; C(\mathbb{Z}_2^6 \times \mathbb{Z}_3, S''_{192}) \;=\;  K_4 \otimes K_4 \otimes M_4 \otimes K_3 $$
and the three removed elements are:
\begin{align*}
x_1 \;&=\; (1,0,0,0,0,0,0) \\    
x_2 \;&=\; (0,1,0,0,0,0,0) \\    
x_3 \;&=\; (1,1,0,0,0,0,0)
\end{align*}
\end{obs}

We note that the Cayley graph $M_4$ is represented here as in Example~\ref{m4}, and clearly $K_t = C(\Gamma,\Gamma \setminus \{0\})$ for any group $\Gamma$ of order~$t$, and specifically here for $\Gamma = \mathbb{Z}_3$ and $\mathbb{Z}_2^2$. We also mention the graph isomorphism $K_4 \otimes K_4 \cong M_4 \otimes M_4$, which leads to other equivalent representations. Note also that the tensor product of Cayley graphs is naturally a Cayley graph on the direct product of the underlying groups.

We then moved on from $G_{192}$ to $G_{768}$ in attempt to find whether it admits a similar structure. The space of linear transformations of $\mathbb{Z}_2^8$ is much larger than the previous one: ${\sim}2^{62}$. However, if there is an approximate 4-vertex factor $A_4 = C(\mathbb{Z}_2^2, \varnothing)$ in the tensor product, then one only needs a $2 \times 8$ submatrix of the transformation to identify it. The cosets of this submatrix row-span would induce a partition of the subgroup $\mathbb{Z}_2^8 \times \{0\}$ into $2^6$ quadruples, most of which are either contained or disjoint from the generating set~$S_{768}$. 

Trying all $2^{16}$ options for such a submatrix, we found one that worked with a small number of switches. Then, continuing as before in the quotient space modulo~$\mathbb{Z}_2^2$, we recovered the full automorphism that yielded an approximate structure for~$S_{768}$. This turned out to be surprisingly similar to the previous structure of~$S_{192}$. In fact, $G_{768}$ is almost a 4-fold blow-up of~$G_{192}$, this time switching $13$ generators rather than $3$.

\begin{obs}
\label{g768}
The graph $G_{768}$ discovered by Parczyk et al.~\cite{parczyk2024new} has the following isomorphic representation:
$$ G_{768} \;\simeq\; C(\mathbb{Z}_2^8 \times \mathbb{Z}_3, S'_{768}) \;\;\;\;\text{where} \;\;\;\; S_{768}' \;=\; S_{768}'' \setminus \{y_1,\dots,y_{13}\} $$
where $S_{768}''$ generates the graph
$$ H_4 \;=\; C(\mathbb{Z}_2^8 \times \mathbb{Z}_3, S''_{768}) \;=\;  M_4 \otimes M_4 \otimes M_4 \otimes A_4 \otimes K_3 $$
and the $13$ removed elements are:
\begin{align*}
y_1   \;&=\; (0, 1, \; 1, 0, \; 1, 1, \; 0, 0, \; 0) & 
y_5   \;&=\; (0, 0, \; 1, 1, \; 0, 0, \; 0, 0, \; 0) &
y_9   \;&=\; (1, 1, \; 0, 1, \; 0, 1, \; 0, 0, \; 0) \\ 
y_2   \;&=\; (1, 0, \; 1, 0, \; 1, 1, \; 0, 0, \; 0) & 
y_6   \;&=\; (0, 0, \; 1, 1, \; 0, 1, \; 0, 0, \; 0)  & 
y_{10}\;&=\; (1, 1, \; 0, 1, \; 0, 1, \; 1, 0, \; 0) \\    
y_3   \;&=\; (0, 0, \; 0, 0, \; 1, 1, \; 1, 0, \; 0) & 
y_7   \;&=\; (1, 0, \; 1, 1, \; 1, 0, \; 0, 0, \; 0) & 
y_{11}\;&=\; (1, 1, \; 1, 0, \; 0, 1, \; 1, 0, \; 0) \\
y_4   \;&=\; (0, 0, \; 0, 1, \; 1, 1, \; 1, 1, \; 0) & 
y_8   \;&=\; (0, 1, \; 1, 1, \; 1, 0, \; 0, 0, \; 0) & 
y_{12}\;&=\; (1, 1, \; 1, 0, \; 0, 0, \; 1, 0, \; 0) \\&&   
y_{13}\;&=\; (1, 1, \; 0, 0, \; 1, 0, \; 0, 1, \; 0) &&
\end{align*}
\end{obs}

In conclusion, the seemingly unstructured graphs by Parczyk et al.~are actually small perturbations of the tensor product $M_4 \otimes M_4 \otimes M_4 \otimes K_3$ and its $4$-fold blow-up. The factors in this tensor product, which is isomorphic to $M_4 \otimes K_4 \otimes K_4 \otimes K_3$, are intriguingly similar to those used in the previous constructions, namely $K_4 \otimes M_4^{\otimes(t-1)}$ and $M_4 \otimes K_4 \otimes K_3 \otimes K_3$ by Thomason. Also the formerly best known $M_4 \otimes K_4 \otimes (K_3 \otimes K_3)^{\odot n}$ by Even-Zohar and Linial may be viewed as a perturbation of blow-ups of the latter tensor product, where ``$\odot n$''  denotes an iterated composition as defined in \cref{rmk:nested} above.

Our main insight from \cref{g192} and \ref{g768} was that good constructions for upper-bounding $c_4$ stay close to the tensor products, even when one conducts a broad search over all Cayley graphs in their ambient groups. This understanding suggested a simple way to search for better graphs, which became our next focus.

As a starting point to the search, we used a Cayley graph that arose from a tensor product similar to the above ones, specifically focusing on products of the form
$$ H_m \;=\; K_3 \otimes M_4 \otimes M_4 \otimes M_4 \otimes A_{m} $$ 
which appeared in our descriptions of both $G_{192}$ and $G_{768}$.
Then, we ran a greedy algorithm, adding or removing elements from the set of generators, until $c_4(G)$ reached a local minimum. Already for $m=8$, with the Cayley representation $A_8 = C(\mathbb{Z}_2^3,\varnothing)$, this procedure yielded $1536$-vertex graphs with 
$$ c_4 \;\leq\; \tfrac{109229489}{1536^3} < 0.030142 $$ This bound is smaller than the currently best-known bounds found by Parczyk et al.~and by McKay. Repeating with $m=16$, we were able to more substantially improve the upper bound to 
$$ c_4 \;\leq\; \tfrac{873768927}{3072^3} \;<\; 0.0301393 $$
This improvement makes a larger step than the previous improvement by McKay's local search method. A~further improvement was achieved for $m=32$, where we started the greedy process from the $2$-fold blow-up of the latter construction. This yielded the slightly lower bound
$$ c_4 \;\leq\; \tfrac{6990125371}{6144^3} \;<\; 0.0301392 $$
The specific generators for these three Cayley graphs are inessential and thus omitted, since they give way to a more general construction in the next section.

\section{Weighted Cayley Graphs}
\label{fox}

Our next step was to examine the Cayley graphs that were generated by the greedy method, and to attempt to identify a general trend. We then observed that generators were only removed and not added, and that many of them differed from each other only in the $A_m$ coordinate of the tensor product. Altogether, the removed group elements had only $13$ different projections on the $\mathbb{Z}_2^6 \times \mathbb{Z}_3$ factor, which corresponds to the graph $M_4 \otimes M_4 \otimes M_4 \otimes K_3$. 

First, we investigated the $13$ obtained elements of $\mathbb{Z}_2^6 \times \mathbb{Z}_3$. Similar to the above discussion in \cref{sec:structure-ppss}, we explored invariant representations of these elements and found that they can be expressed in a highly symmetric form, as shown below.

\begin{definition}
\label{def:13zw}
Let $S_{13}$ be the following set of $13$ \emph{special} elements in $\mathbb{Z}_2^6 \times \mathbb{Z}_3$: 
\begin{align*}
z_1\;=\;&(0,0,\;1,1,\;0,1,\;0)  &
z_3\;=\;&(0,0,\;0,1,\;1,1,\;0)  &
z_5\;=\;&(0,1,\;0,0,\;1,1,\;0) \\
\overline{z_1}\;=\;&(1,1,\;0,0,\;1,0,\;0) &
\overline{z_3}\;=\;&(1,1,\;1,0,\;0,0,\;0) &
\overline{z_5}\;=\;&(1,0,\;1,1,\;0,0,\;0) \\[0.5em]
z_2\;=\;&(0,0,\;1,1,\;1,0,\;0) &
z_4\;=\;&(0,0,\;1,0,\;1,1,\;0) &
z_6\;=\;&(1,0,\;0,0,\;1,1,\;0) \\
\overline{z_2}\;=\;&(1,1,\;0,0,\;0,1,\;0) &
\overline{z_4}\;=\;&(1,1,\;0,1,\;0,0,\;0) &
\overline{z_6}\;=\;&(0,1,\;1,1,\;0,0,\;0) \\[0.5em]
w \;=\; & (1,1,\;1,1,\;1,1,\;0) &&&&&
\end{align*}
\end{definition}
It is evident from this representation that the sets $\{z_1,\dots,z_6,\overline{z_1},\dots,\overline{z_6}\}$ and $\{w\}$ are orbits of natural symmetries of the construction: permuting the three $M_4$ factors in the tensor product, and permuting the two $\mathbb{Z}_2$ coordinates within each $M_4 = C(\mathbb{Z}_2^2,\{(1,1)\})$. Note that adding $w$ in $\mathbb{Z}_2^6 \times \mathbb{Z}_3$ to $\{z_1,\dots,z_6\}$ yields $\{\overline{z_1},\dots,\overline{z_6}\}$ respectively. It is not clear if these special $13$ generators are related to the 13 generators removed in the construction of $G_{768}$ from \cref{g768}, which did not admit such a symmetric structure.

We then turned to look for structure in the complementary $m$-element factor, within each of the 13 sets of removed generators. However, as far as we could see, it appeared that only the size of each set really mattered, without any consistent pattern recurring between different sets. This disorder suggested that perhaps structural properties are mostly irrelevant in these sets, and one could just as well take \emph{random} sets of values in the $A_m$ coordinate.  This observation motivated us to consider \emph{weighted Cayley graphs}, as introduced above in~\cref{def-weighted-cayley}. Recall that for a weighted graph $W = (\Gamma,p)$, we have $c_t \leq c_t(W)$ as discussed after \cref{limiting-weighted}.
The natural next step was to determine the optimal weights $p(g)$ for the $13$ generators in \cref{def:13zw}.

To find the best $13$ weights, or a better weighted Cayley graph in general, we performed the following 
iterative refinement process. First, we ran the greedy algorithm as before, starting from the tensor product $M_4^{\otimes 3} \otimes K_3 \otimes A_m$ and adding or removing generators. This yielded a weighted Cayley graph $W$, with weights in $\{0,1\}$ for all $3 \cdot 2^{6} \cdot m$  group elements. Next, we examined whether replacing any weights by $\frac{1}{2}$ would improve the upper bound~$c_4(W)$, and repeated until no such change helped. Then, we tried changing each weight by~$\pm \frac14$, again repeating until no such change helped for any generator. Then, we moved to steps of~$\pm \frac18$, and then $\pm\tfrac{1}{16}$, and so on. On some occasions, we found that examining  steps that increase one weight $p(g)$ and decrease another one $p(g')$ can significantly speed up this search. We also experimented with other slight variations of the method, such as modifying the starting point. 

Already for $m=1$, with no extra factor to the graph,
this iterative greedy algorithm gave rise to the following improved construction. Our starting point was the graph $H_1 = M_4 \otimes M_4 \otimes M_4 \otimes K_3$, represented as $H_1 =  C(\mathbb{Z}_2^6 \times \mathbb{Z}_3, S_1)$, where the generating set $S_1$ is essentially the same as $S_{192}''$ from \cref{sec:structure-ppss}, appropriately representing the group elements generating~$H_1$. As usual, the indicator function $\mathbbm{1}[g \in S_1]$ is defined to equal~$1$ if $g \in S_1$ and~$0$ otherwise. 

\begin{samepage}
\begin{prop}
\label{w192}
The weighted Cayley graph $W_{192} = (\mathbb{Z}_2^6 \times \mathbb{Z}_3, p)$, 
with the weight function $p : \mathbb{Z}_2^6 \times \mathbb{Z}_3 \to [0,1]$ given by
$$ p(g) \;=\; \begin{cases} 
\alpha \approx 0.7792 & g \in \{z_1,\dots,z_6,\overline{z_1},\dots,\overline{z_6}\} \\
\beta \approx 0.5343 & g = w \\
\mathbbm{1}[g \in S_1] & \text{otherwise}
\end{cases} $$
yields the upper bound
$$ c_4 \;\leq\; c_4(W_{192})\;<\; 0.03013898 $$
\end{prop}    
\end{samepage}

The constants $(\alpha,\beta)$ are algebraic numbers that minimize over $[0,1]^2$ the following bivariate polynomial which expresses $192^3 \cdot c_4(W_{192})$:
\begin{align*}
P_{192}(\alpha,\beta) \;=\; &72\alpha^4\beta^2 - 144\alpha^4\beta - 288\alpha^3\beta^2 + 1224\alpha^4 + 2304\alpha^3\beta + 648\alpha^2\beta^2 + 3\beta^4 \\& - 7008\alpha^3 - 4176\alpha^2\beta - 576\alpha\beta^2 - 16\beta^3 + 66888\alpha^2 + 9216\alpha\beta + 990\beta^2 \\& - 97344\alpha - 6552\beta + 251655
\end{align*} 
It is interesting to note that $\alpha$ and $\beta$ are not far from $3/4$ and $1/2$ respectively, proportions that are obtainable by setting $m=4$ for the $A_m$ factor in the unweighted setting. This might hint at why $768$-vertex graphs perform significantly better than $192$-vertex graphs in~\cref{sec:structure-ppss}. 

We then turned to run the weighted greedy algorithm with $m > 1$, multiplying the initial graph by an additional $A_m$ factor. A~sequence of several improved constructions, which are omitted from this account, led us to the following one, with $m=8$ and $A_m = C(\mathbb{Z}_2^3,\varnothing)$. The resulting weighted graph and upper bound are described in the following proposition.

\begin{prop}
\label{w1536}
The weighted Cayley graph $W_{1536} = ((\mathbb{Z}_2^6 \times \mathbb{Z}_3) \times \mathbb{Z}_2^3, q)$, 
with the weight function   $q(g,h)$ for $g \in \mathbb{Z}_2^6 \times \mathbb{Z}_3$ and $h \in \mathbb{Z}_2^3$, given by 
\begin{center}
\begin{tabular}{c||c|c|c|c|c|c|c|c||c}
$g \setminus \, h$
& 000 & 001 & 010 & 011 & 100 & 101 & 110 & 111 & {\color{gray}subgroup}
\\ \hline\hline
$z_1, \overline{z_1}$ & $\gamma$ & $\gamma$ & 1 & 1 & $\gamma$ & $\gamma$ & 1 & 1 & {\color{gray}$010^{\perp}$}
\\ \hline
$z_2, \overline{z_2}$ & 1 & $\gamma$ & 1 & $\gamma$ & $\gamma$ & 1 & $\gamma$ & 1 & {\color{gray}$101^{\perp}$}
\\ \hline
$z_3, \overline{z_3}$ & $\gamma$ & $\gamma$ & $\gamma$ & $\gamma$ & 1 & 1 & 1 & 1 & {\color{gray}$100^{\perp}$}
\\ \hline
$z_4$ & 1 & $\gamma$ & $\gamma$ & 1 & $\gamma$ & 1 & 1 & $\gamma$ & {\color{gray}$111^{\perp}$}
\\ \hline
$\overline{z_4}$ & $\gamma$ & 1 & 1 & $\gamma$ & 1 & $\gamma$ & $\gamma$ & 1 & {\color{gray}$111^{\perp}$}
\\ \hline
$z_5, \overline{z_5}$ & 1 & $\gamma$ & 1 & $\gamma$ & 1 & $\gamma$ & 1 & $\gamma$ & {\color{gray}$001^{\perp}$}
\\ \hline
$z_6, \overline{z_6}$ & $\gamma$ & $\gamma$ & 1 & 1 & 1 & 1 & $\gamma$ & $\gamma$ & {\color{gray}$110^{\perp}$}
\\ \hline
$w$ & 0 & 0 & 0 & 1 & $\delta$ & 1 & 1 & $\delta$ & 
\end{tabular}
\end{center}
and $q(g,h) = p(g) = \mathbbm{1}[g \in S_1]$ for other values of $g$, where
$$ \gamma \;\approx\; 0.5585, \;\;\;\; \delta \;\approx\; 0.639$$
yields the upper bound
$$ c_4 \;\leq\; c_4(W_{1536})\;<\; 0.03013889 $$
\end{prop}

At first impression, the construction in \cref{w1536} shows some structure, but also intricate details. While it was found by optimizing over $13 \cdot 8 = 104$ real parameters, we ended up with only two nontrivial constants $(\gamma,\delta)$, which are algebraic numbers and computable to arbitrary precision. In each of the $12$ rows corresponding to $g=z_i$ or $\overline{z_i}$, the weight function $q(g,h)$ splits into two cases, forming a pattern reminiscent of an Hadamard code. The \emph{splitting} depends solely on whether $h$ lies in a certain subgroup of $\mathbb{Z}_2^3$, which is specified for convenience in the supplementary last column of the table. The bottom row corresponding to $g=w$ looks more arbitrary and mysterious. In conclusion, this construction merits further examination, which we pursue in the following section.

\begin{rmk}
\label{speed}
We include some details on computational aspects. The various stages of this search required computing the limiting Ramsey multiplicity $c_4(G)$ for various graphs $G$, and more generally $c_4(W)$ for weighted graphs~$W$. Naively, it seems that each computation of $c_4(W)$ runs in $O(n^4)$ time complexity, where $n$ is the number of vertices, since one has to take into account all $4$-cliques and $4$-anticliques. If the weighted graph comes from a Cayley construction, $W = (\Gamma, p)$ as in \cref{def-weighted-cayley}, then the time complexity reduces to $O(n^3)$, by fixing one of the $4$ vertices to $0 \in \Gamma$, and using the translation symmetry of the Cayley graph. Since in our search algorithm we examine adjustments to the weight $p(g)$ of any group element $g \in \Gamma$, each iteration costs $O(n^4)$ time again, which might be quite large for, say, $n = 1536$.

However, one may notice that when adjusting the weight of a given generator $g$ in a given weighted Cayley graph~$W$, the only effect on $4$-cliques and $4$-anticliques comes from sets $S$ of the form $S = \{0,g_1,g_2,g_3 \} \subseteq \Gamma$, where $g \in S-S$. Since there are only $O(n^2)$ such sets, it is more efficient to adjust only the contribution of these sets to~$c_4(W)$, when examining a different~$p(g)$. This calculation splits into around $10$ different cases according to which ones of the $6$ differences in $S-S$ equal~$g$, which might depend in turn on whether any of $\{g, 2g, 3g, 4g\}$ equal zero. With this acceleration, we were able to implement one iteration of the search over all $g \in \Gamma$ in total running time~$O(n^3)$.

This kind of speed-up can save a factor of $n$ when searching new constructions to upper bound $c_t(W)$ for any~$t \geq 4$. For example, an iteration for $c_5(W)$ requires $O(n^4)$ rather than $O(n^5)$ time. However, the number of cases to consider grows quite significantly with~$t$.
\end{rmk}

\begin{rmk}
\label{ind}
To demonstrate that our methods are useful for other extremal problems on graphs, we present progress on some instance of the inducibility problem. The \emph{inducibility} $I(F)$ of a graph $F$ is the limit of the maximum possible density of induced copies of~$F$ over all $n$-vertex graphs, as $n$ tends to infinity. This problem was introduced by Pippenger and Golumbic~\cite{pippenger1975inducibility}, and has drawn a large amount of attention in the last 50 years, see \cite{vsiravn1984new,bollobas1986maximal,brown1994inducibility,bollobas1995maximal,hatami2014inducibility,hirst2014inducibility,even2015note,hefetz2018inducibility,norin2019bound,pikhurko2019strong,yuster2019exact,lidicky2023c,ueltzen2024characterizing,bodnar2025some,yuster2026inducibility, liu2026inducibility}. 

Applying our techniques to this problem, we were able to improve the lower bound on the inducibility of the 5-vertex graph consisting of a 4-vertex path and an isolated vertex. The current best bounds so far have been $0.133413966<I(P_4 \cup v) < 0.14470304$, given by Even-Zohar and Linial \cite[Table 2, numerical estimates]{even2015note}. We improve the lower bound to $0.13913477 < I(P_4 \cup v)$, cutting the gap between bounds by more than half. The bound was obtained by running the weighted greedy algorithm on the graph $G = K_5 \otimes K_5 \otimes K_3$. 
The resulting weighted graph was $(\mathbb{Z}_5 \times \mathbb{Z}_5 \times \mathbb{Z}_3, p)$ where the nonzero weights are $p(0,1,1)=p(1,2,0)=1$, $p(0,0,1) \approx 0.9607$, $p(2,4,1) \approx 0.4207$, and $p(1,0,1) \approx 0.8669$, up to the symmetries $p(x,y,z)=p(-x,-y,-z)=p(x-y,x+y,z)$.
We did not analyze this weighted graph or attempt to further optimize the bound, though we do expect it to be improvable within these techniques.
\end{rmk}

\section{Analysis of the Splittings}
\label{sec:analysis-splittings}

In this section, we analyze in further detail how the additional factor in the construction described in \cref{w1536} makes it perform better than the preceding ones. Our insights from this analysis shed new light on the method, and are implemented later in the improved construction which proves \cref{main}. They are also useful for speeding up the computation.

At first glance, it seems that the constructions given in \cref{w192} and \cref{w1536} attempt to solve highly complex intractable optimization problems with many moving parts. Nevertheless, we observe that they actually reduce to a significantly smaller dimension, thanks to the many structural symmetries in the tensor product graph and in the set of special generators $S_{13} = \{z_1,\overline{z_1}\dots,w\}$. While our analysis in this section is quite specific for these particular generators in the particular group, the underlying principles are potentially more general.

We mainly focus on gaining intuition how one reduces the density of $4$-cliques and $4$-anticliques by the transition from $W_{192}$ to $W_{1536}$. One can observe that the constants in \cref{w1536} approximately average to those in \cref{w192}. Namely, $\tfrac12(1+\gamma) \approx \alpha$, and $\frac18(3 + 2\delta) \approx \beta$. In fact, in leading order, the weighted graph $W_{1536}$ may approximately be viewed as a refinement of $W_{192}$. Each one of the $13$ nontrivial weights $p(g), g \in S_{13}$ is redistributed unevenly according to the new $\mathbb{Z}_2^3$ component, split between the eight values of $q(g,h), h \in \mathbb{Z}_2^3$. This results in the improvement from $c_4(W_{192})$ to $c_4(W_{1536})$.

To understand how this redistribution of weights helps, we first observe that the count of $4$-cliques and $4$-anticliques changes only for quadruples of $g$ where some differences form a $3$-cycle or a $4$-cycle of special generators from~$S_{13}$. Indeed, without such cycles, the four summations over~$h$ in $W_{1536}$ are equivalent to averaging nontrivial weights for at most one edge at a time, which yields the same contribution as for the averaged construction~$W_{192}$.

Thus, we first list all types of quadruples, multisets of $4$ elements in the first $\mathbb{Z}_2^6 \times \mathbb{Z}_3$ factor, whose contribution indeed depends on the second $\mathbb{Z}_2^3$ factor. By translation invariance, it is sufficient to assume that one of the four elements is~$0$. A~straightforward case analysis shows that 3-cycles or 4-cycles of special generators from $S_{13}$ occur for quadruples of the following $10$ types:
\begin{enumerate}[label=(\alph*)]
\item[(3)] 
$\{0,z_i,\overline{z_i},g\}$: Such a quadruple of vertices gives rise to a \emph{triangle} of special differences $(z_i,\overline{z_i},w)$. The remaining vertex
$g$ can be any element of $\mathbb{Z}_2^6 \times \mathbb{Z}_3$  such that the weights $p(g),p(g+z_i),p(g+\overline{z_i})$ are either all~$1$ or all~$0$. Our goal is to redistribute the three weights around the $3$-cycle, $p(z_i)$, $p(\overline{z_i})$ and $p(w)$ to induce fewer triangles and anti-triangles, and hence fewer $K_4$ and $A_4$. 

We note that some special values for $g$ such as $0$, $z_i$, $w$, $z_i+z_j$ are excluded from this case, and included in the subsequent ones. 

\item[(4)]
There are several configurations that give rise to \emph{squares} with special differences:
\begin{enumerate}
\item
$\{0,0,z_i,z_j\}$ for $i \neq j$ gives rise to the 4-cycle $(z_i,z_i,z_j,z_j)$.
\item 
$\{0,z_i,z_j,z_i+z_j\}$ for $i \neq  j$ gives rise to the $4$-cycle $(z_i,z_j,z_i,z_j)$.
\item 
$\{0,z_i,z_j,z_i+\overline{z_j}\}$ for $i \neq j$, gives rise to the 4-cycle $(z_i,z_j,\overline{z_i},\overline{z_j})$.
\item 
$\{0,0,z_i,z_i\}$ gives rise to the cycle $(z_i,z_i,z_i,z_i)$.
\item 
$\{0,0,w,w\}$ gives rise to $(w,w,w,w)$.
\end{enumerate}

Here, it is similarly desirable to redistribute the weights such that these five types of 4-cycles induce fewer squares and anti-squares. Thus the relevant cases are where the two ``diagonal'' differences yield either two edges or two non-edges. 

In this list, it is understood that $z_i$ can be replaced with $\overline{z_i}$, and similarly $z_j$ with $\overline{z_j}$. Note that cases (a), (d), and (e) can only contribute anti-squares since $p(0)=0$, and case (c) is always irrelevant since $\{p(z_i+z_j),p(z_i+\overline{z_j})\} = \{0,1\}$ for every pair $\{z_i,z_j\}$ by the tensorial construction. 
\item[(5)] 
Also several configurations yield five special differences, a square with one diagonal:
\begin{enumerate}
\item 
$\{0,w,z_i,z_j\}$ for $i\neq j$ gives rise to the differences $z_i,z_j,\overline{z_i},\overline{z_j},w$
\item 
$\{0,0,z_i,\overline{z_i}\}$ gives rise to $z_i,z_i,\overline{z_i},\overline{z_i},w$\item 
$\{0,0,z_i,w\}$ gives rise to $z_i,z_i,w,w,\overline{z_i}$
\end{enumerate}
Similar to the above cases, one would like to redistribute the weights of these five special differences, to induce five edges simultaneously less often than average if $p=1$ for the remaining generator, and fewer non-edges if $p=0$. As above, since $p(0)=0$ only the latter is relevant in cases (b) and~(c). Case (a) contributes both 4-cliques and 4-anticliques, which turns out to depend on whether the differences $z_i$ and $z_j$ appear in adjacent or disjoint edges.
\item[(6)]
$\{0,z_i,\overline{z_i},w\}$: For this quadruple, all $6$ differences $z_i,z_i,\overline{z_i},\overline{z_i},w,w$ are special. One would like to redistribute their weights to make the configuration induce fewer $K_4$ and~$A_4$.
\end{enumerate}
To summarize, only quadruples of these $10$ types affect the density of $K_4$ and $A_4$ in the resulting weighted graph, if we multiply $\mathbb{Z}_2^6 \times \mathbb{Z}_3$ by an additional factor and reallocate the weights $\alpha$ and $\beta$ according to the new component. 

In the rest of this section, we analyze which types are most dominant in the transition from $W_{192}$ to $W_{1536}$, and what are the main ``forces'' that shape the improved construction.

\begin{itemize}
\item[(I)] 
\textbf{Cliques vs anticliques}

\nopagebreak
To first order, the amount by which the limiting multiplicity of $4$-cliques and $4$-anticliques decreases is a certain combination of the changes contributed by each type. The effect of each type linearly depends on how often it occurs in the original weighted graph~$W_{192}$, giving rise to some easily-computable coefficients whose exact values are omitted from this account, being inessential to the present discussion. 

A first observation about the different effects is that only the four types (3), (4b), (5a), and~(6) contribute $4$-cliques to $c_4(W_{192})$, while all ten types except for (4c) contribute $4$-anticliques. However, when considering quantitatively the contribution of $K_4$ and~$A_4$ across all these types of affected configurations, one finds that $4$-cliques occur more than ten times as often as $4$-anticliques, a disparity largely attributable to $\alpha$ being closer to~$1$ than to~$0$. It is hence not surprising that the main improvement in the weighted graph $W_{1536}$ from \cref{w1536} is by reducing the number of cliques, even at the price of increasing the number of anticliques by a significant but smaller amount. 

Specifically, the single most common configuration of special generators that appears in $4$-cliques is a triangle with differences $(z_i, \overline{z_i}, w)$. Indeed this $3$-cycle occurs in type (3), twice in type (5a), and four times in type~(6), three out of the four dominant types. By reducing the number of triangles ($K_3$) occurring in these $3$-cycles, one can decrease the number of $4$-cliques~($K_4$). Eliminating triangles might increase the number of anti-triangles ($A_3$) along such 3-cycles, and thereby give rise to extra $4$-anticliques ($A_4$) in quadruples of types (3), (5a),~(6) as well as in types (5b),~(5c), but the decrease in $K_4$ dominates the increase in $A_4$. For simplicity, we usually consider the combined net contribution of these five types together, even though they affect the densities of monochromatic $4$-cliques in somewhat different ways and rates. 

To summarize, the transition to the improved construction $W_{1536}$ with fewer monochromatic 4-cliques mainly hinges on reducing the number of triangles arising from 3-cycles with differences $(z_i, \overline{z_i}, w)$.

\item [(II)]
\textbf{Splitting weights}

\nopagebreak
To analyze the role of a $3$-cycle such as $(z_1,\overline{z_1},w)$ in the weighted graph $W_{1536}$, we first consider a smaller improved weighted graph $W_{384}$, where we multiply the underlying group of $W_{192}$ by the factor~$\mathbb{Z}_2$ rather than~$\mathbb{Z}_2^3$. In this simpler construction, the weight function $q_2:(\mathbb{Z}_2^6 \times \mathbb{Z}_3) \times \mathbb{Z}_2 \to [0,1]$ reassigns the weights $\alpha$ and $\beta$ of the three special generators as follows:
$$ q_2(z_1,h) \;=\; q_2(\overline{z_1},h) \;=\; \begin{cases}
1 & h=0 \\
2\alpha-1 & h=1
\end{cases} \qquad q_2(w,h) \;=\; \begin{cases}
2\beta-1 & h=0 \\
1 & h=1
\end{cases} $$
We retain $q_2(g,h) = p(g)$ as in $W_{192}$ for all other~$g$, including the remaining special generators $z_2,\overline{z_2},\dots,z_6,\overline{z_6}$. We show that splitting the weights in this manner results in fewer induced $K_3$'s on every $3$ vertices around such a $3$-cycle, as desired. As a result, we have fewer $K_4$'s in quadruples that contain such $3$-cycles, namely of the types (3), (5a), and~(6). 

Indeed, for every three vertices with differences $z_1,\overline{z_1},w$ in the original $\mathbb{Z}_2^6 \times \mathbb{Z}_3$ coordinate, there are four options for the differences in the new $\mathbb{Z}_2$ coordinate: $000,011,101,110$. While in the original $W_{192}$ these 3-cycles contribute  $\alpha^2\beta$ triangles, after splitting we average the four options and the proportion of triangles reduces to
$$ \frac14 \sum_{h+h'+h'' \equiv 0} q_2(z_1,h) q_2(\overline{z_1},h') q_2(w,h'') \;=\; \alpha^2\beta - (1-\alpha)^2(1-\beta) \;<\; \alpha^2\beta $$
This computation can be understood through its Fourier interpretation, as it is in fact a convolution over $\mathbb{Z}_2$ of the three split weight functions. The remaining term $\alpha^2 \beta$ is the product of the \emph{averaging} Fourier components $\tfrac12[q_2(\cdot,0)+q_2(\cdot,1)]$ over the generators $\{z_1,\overline{z_1},w\}$. The new term $(1-\alpha)^2(\beta-1)$ introduced by the splittings is the product of the \emph{bias} Fourier components, defined as $\tfrac12[q_2(\cdot,0)-q_2(\cdot,1)]$.

This raises the question why the split weights $\gamma_1 = 2\alpha-1$ and $\delta_1 = 2\beta-1$ are such that, upon averaging over the $\mathbb{Z}_2$ factor, the resulting total weights are $\alpha$ and $\beta$ as in~$W_{192}$. These choices turn out to be almost optimal, up to a possible fine-tuning of $\gamma_1$ and $\delta_1$ by order of~$0.001$, which hardly affects the resulting~$c_4(W_{384})$. Some intuition for this phenomenon is that the average weights affect all quadruples where any of the special generators occur as a difference, while the splitting particularly improves quadruples with certain $3$-cycles and $4$-cycles, which are far less common. Therefore, to first order, when splitting a weight, one should approximately preserve the average over the different cases, and our analysis is carried out under this assumption.

By a calculation similar to the above, this splitting comes at the price of increasing the number of induced $A_3$'s on such $3$ vertices, and hence $A_4$'s for the above five types of quadruples. Still, the total decrease in $K_4$ is greater than the increase in~$A_4$. Another unwanted result of this splitting is an increase in the number of anti-squares for 4-cycles of types~(4d) and~(4e), giving rise to some extra~$A_4$'s as explained in step~(V) below. Again, these types are less common than $3$-cycles and their effect is relatively negligible.

One can already identify splittings of this kind in the improved construction~$W_{1536}$ from \cref{w1536}. For example, the weights $q(z_5,h)$ and $q(\overline{z_5},h)$ are either $1$ or $\gamma \approx 2\alpha-1$, depending only on the third coordinate of $h \in \mathbb{Z}_2^3$, i.e.~on a single $\mathbb{Z}_2$ component. Splitting the weights of $z_i, \overline{z_i}$ and $w$ according to the same index-2 subgroup is equivalent to taking $q_2$ as above. This way of splitting is expected to maximize the effect on triangles. In $W_{1536}$, every pair $q(z_i,h)$ and $q(\overline{z_i},h)$ depend on such a common component of $h$, but the splitting in $q(w,h)$ is more complicated for reasons elaborated below.

Suppose that one switches the two cases $h=0$ and $h=1$ in exactly two of the three functions $q_2(z_i,h)$, $q_2(\overline{z_i},h)$, and $q_2(w,h)$. Then, the density of triangles and the improved $c_4(W_{384})$ can be seen to be exactly the same. This means that splittings can occur in several possible forms. In $W_{1536}$, the weights $q(z_3,h)$ and $q(\overline{z_3},h)$ for example, \emph{both} depend inversely on the first coordinate of $h$, where $0$ yields the weight~$\gamma$, and $1$ yields the weight~$1$. Cases with identical $q(z_i,\cdot)$ and $q(\overline{z_i},\cdot)$ are named \emph{straight splittings}, and cases where $q(z_i,\cdot)$ and $q(\overline{z_i},\cdot)$ are opposite to each other
are named \emph{twisted splittings}. For example, the splittings of $q(z_4,h)$ and $q(\overline{z_4},h)$ in $W_{1536}$ are twisted.

\item[(III)] 
\textbf{Orthogonal splittings}
\nopagebreak

To amplify the improvement from splitting, we would like to repeat the above treatment of $z_1$ and $\overline{z_1}$ in $W_{384}$, for each pair of special generators $\{z_1,\overline{z_1}\},\dots,\{z_6,\overline{z_6}\}$. Indeed, introducing an additional identical splitting of $q_2(z_2,h)$ and 
$q_2(\overline{z_2},h)$ results in a weighted graph $W_{384}'$, which yields a slightly lower upper bound on~$c_4$. However, it turns out that repeating for $z_3,z_4,\dots$ does not further improve the Ramsey multiplicity anymore. The reason is that every two splittings of $\{z_i,\overline{z_i}\}$ and $\{z_j,\overline{z_j}\}$ also ``interfere'' with each other, in a way that causes an unwanted increase in monochromatic $4$-cliques. 

To demonstrate the problem, suppose that we indeed split both $\{z_1,\overline{z_1}\}$ and $\{z_2,\overline{z_2}\}$ according to the same new $\mathbb{Z}_2$ coordinate. Then, we look at the effect on quadruples of types (4a) and~(4b). These quadruples contain squares of special differences such as $(z_1,z_1,z_2,z_2)$ or $(z_1,z_2,z_1,z_2)$. In either case, since we split the weights $\alpha$ of both generators into $(2\alpha-1,1)$, when we average around the 4-cycle as above, the number of induced anti-squares increases by $(1-\alpha)^4$, resulting in more $4$-anticliques. For quadruples of type~(4b), a similar increase of $4$-cliques occurs as well.

The solution to this issue involves introducing two separate group factors for the two splittings. To demonstrate, we consider a larger weighted Cayley graph $W_{768}$, with a weight function $q_4 : (\mathbb{Z}_2^6 \times \mathbb{Z}_3) \times \mathbb{Z}_2 \times \mathbb{Z}_2 \to [0,1]$ which reassigns the weight $\alpha$ as follows:
\begin{align*}
& q_4(z_1,h,h') \,=\, q_4(\overline{z_1},h,h') \,=\, \begin{cases}
1 & h=0 \\
\gamma & h=1
\end{cases} \quad\;\; q_4(z_2,h,h') \,=\, q_4(\overline{z_2},h,h') \,=\, \begin{cases}
1 & h'=0 \\
\gamma & h'=1
\end{cases}
\end{align*} 
where $\gamma = 2\alpha-1$. Of course, this raises the question how to split the weight $\beta$ into the four entries $q_4(w,h,h')$. We postpone this issue to step~(IV) below, and now observe that the 4-cycles problem is resolved.

Indeed, when averaging over the $64$ quadruples of differences in $(\mathbb{Z}_2 \times \mathbb{Z}_2)^4$ that sum to $(0,0)$, the unwanted increase in $4$-squares and $4$-antisquares for types (4a) and (4b) is completely avoided. These quadruples are mapped equally into all combinations in $\{1,\gamma\}^4$, so that the average weights of squares is $(\frac{1+\gamma}{2})^4 = \alpha^4$ as in the original weighted graph~$W_{192}$. Thus, the use of two separate coordinates  cancels out any effect of the splittings on such 4-cycles.

If the splitting of $q(z_i,\cdot)$ and $q(\overline{z_i},\cdot)$ and the splitting of $q(z_j,\cdot)$ and $q(\overline{z_j},\cdot)$ depend on different $\mathbb{Z}_2$ components as above, then we say they are \emph{orthogonal}. For example, in the weight function $q$ of $W_{1536}$ from \cref{w1536}, the two splittings of $\{z_3,\overline{z_3}\}$ and $\{z_5,\overline{z_5}\}$ are orthogonal. 

More generally, two splittings may be considered \emph{orthogonal} with respect to any direct product decomposition of the group $\mathbb{Z}_2^3$. In this sense, the six splittings of $q(z_i,\cdot)$ and $q(\overline{z_i},\cdot)$ in $W_{1536}$ for $i \in \{1,\dots,6\}$ are all pairwise orthogonal. It is sufficient to observe that each splitting depends on a subgroup $k^\perp$ for a different $k \in \mathbb{Z}_2^3 \setminus \{0\}$, as indicated in the last column of the table defining $q$ in \cref{w1536}. In some sense, this explains why the additional group factor $\mathbb{Z}_2^3$ proved useful. Such a set of orthogonal splittings would not have been possible for a smaller factor.

There are many possible choices for a system of orthogonal splittings such as the one given by the table in \cref{w1536}. At this point, it is still unclear whether this particular system is preferable and why, except that it was found by the greedy search.

\item[(IV)] 
\textbf{Correlated Splittings}
\nopagebreak

More urgently, it is still unclear how to split the weight $q_4(w,h,h')$ in~$W_{768}$ corresponding to the generator~$w$. The problem is that $w$ appears in both kinds of 3-cycles. If we care about splittings for the 3-cycle $(z_1, \overline{z_1},w)$ and let it depend only on $h$, then we completely miss the improvement from $3$-cycles of the form $(z_2, \overline{z_2},w)$, and vice versa. It turns out that a ``compromise'' such as the following one yields a better value of~$c_4(W_{768})$ than favoring either splitting individually.
$$ q_4(w,h,h') \;=\; \begin{cases}
0 & h=h'=0 \\
1 & h=h'=1 \\
\delta_2 = 2\beta - \frac12 & h \neq h' 
\end{cases} $$
A computation shows that this splitting retains most of the double decrease in triangles, while avoiding the increase in monochromatic $4$-cycles due to reusing the same splitting.

One may interpret this choice of splitting for $w$ as an attempt to simultaneously maximize its \emph{correlation} with both splittings of $\{z_1,\overline{z_1}\}$ and $\{z_2,\overline{z_2}\}$. For either of the two 3-cycles $(z_i,\overline{z_i},w)$, the splittings of $\{z_i,\overline{z_i}\}$  depend on one of the two coordinates $h$ and~$h'$, so we average over the other one. The ``effective'' splittings are $(1,2\alpha-1)$ for $z_i$ and $\overline{z_i}$ and $(\beta-\tfrac14,\beta+\tfrac14)$ for $w$, rather than the $(2\beta-1,1)$ we had for $w$ before. Note that the correlation is negative and should be maximized in absolute value. The desired decrease in the number of triangles is accordingly smaller, linearly in this correlation as $w$ occurs once around the 3-cycle. This is indeed the price of splitting multiple 3-cycles while avoiding extra squares and antisquares along 4-cycles. 

We note that the decrease in triangles is linear in the correlation only for the main type~(3), whereas for the less common types with multiple 3-cycles, namely (5a) and (6), it might be somewhat smaller or larger. Another small positive gain from this splitting of $w$ comes from 4-cycles of type (4e) and will be discussed below, in Item~(V). We do not precisely analyze these second-order effects, although they are, of course, present in our computations.

The above weight function $q_4$ optimizes the total correlation between the splitting of $w$ and each of the splittings of $\{z_1,\overline{z_1}\}$ and $\{z_2,\overline{z_2}\}$. Similarly, for the six separate splittings of $\{z_i,\overline{z_i}\}$ in $W_{1536}$, one would, to first order, choose a splitting of 
$w$ that maximizes its total correlation with these six splittings. Since each correlation is linear in the split weights $q(w,h), h \in \mathbb{Z}_2^3$, so is their sum. Thus, we end up with a linear programming (LP) problem. Given splittings for $\{z_i,\overline{z_i}\}$, we split $w$ to optimize a linear functional over a polytope, which is the intersection of the cube $[0,1]^8$ with the hyperplane on which the eight entries average to $\beta$. 

The solution to this LP problem is simple. First, assign the value $0$ to the entries with largest coefficients and the value $1$ to smallest ones, as long as having an average of $\beta$ is still feasible. Eventually, all undetermined entries have the same coefficient, and can be assigned a common value $\delta \in (0,1)$ to satisfy the condition of averaging to~$\beta$ . This solution is consistent with the bottom row in the table of \cref{w1536}. Indeed, this initially peculiar splitting is precisely what results from applying the procedure to the preceding rows.

Apparently, at the last stage one might as well split the remaining weight \emph{unevenly} between the remaining entries as they have the same coefficient. For example in $W_{1536}$ we could write $\delta + x$ and $\delta - x$, instead of the two $\delta$ entries. This choice has minor implications, only for the contribution of types where the difference $w$ occurs more than once, namely (4e), (5c), and~(6). The next step~(V) demonstrates why equal splittings are generally preferable in such situations.

\item[(V)] 
\textbf{Regarding 4-Cycles}
\nopagebreak

Suppose that by some orthogonal splittings of the weights for $z_i, \overline{z_i}$ with optimally correlated weights for~$w$, we have minimized the total contribution of 3-cycles of special generators to the Ramsey multiplicity. Then, it is natural to ask whether one can split weights further, or differently, and gain any improvement also from 4-cycles. Specifically, we ask whether the quadruples of the four types (4a), (4b), (4d) and~(4e) can give rise to even fewer monochromatic 4-cliques. 

In the following, we consider splittings that are performed with respect to a group factor of the form $\mathbb{Z}_2^d$, as in \cref{w1536}, although a similar argument applies to any abelian group. Consider a 4-cycle of special generators, and suppose that its original weights are split according to weight functions $q_i : \mathbb{Z}_2^d \to [0,1]$. Since the four differences around the 4-cycle add up to zero, the total weight of squares is the convolution of these functions, similarly to the case of 3-cycles considered above in step~(II). Thus, in terms of Fourier components, the density of squares around such a 4-cycle is:
$$\frac{1}{2^{3d}}\sum_{h_1+h_2+h_3+h_4=0}q_1(h_1)q_2(h_2)q_3(h_3)q_4(h_4) \;=\; \sum_{k \in \mathbb{Z}_2^d} \hat{q}_1(k)\hat{q}_2(k)\hat{q}_3(k)\hat{q}_4(k) $$ 
The expression for antisquares is similar, using the complements $q_i'(h_i) = 1-q_i(h_i)$. 

We analyze the sum over the Fourier components. The key observation is that all differences appear with even multiplicities in the relevant 4-cycles of types: $(z_i,z_i,z_j,z_j)$, $(z_i,z_j,z_i,z_j)$, $(z_i,z_i,z_i,z_i)$, and $(w,w,w,w)$. Consequently, the terms in the sum are nonnegative, having the form $\hat{q}_{z_i}(k)^2 \hat{q}_{z_j}(k)^2$ or $\hat{q}_{z_i}(k)^4$, or $\hat{q}_{w}(k)^4$. The first term, corresponding to $k=0$ is simply $\alpha^4$ or $\beta^4$, the product of the four averages assumed to coincide with original weights in $W_{192}$ prior to splitting. Thus, the effect of splitting comes from other nonzero terms, which might only increase the amount of squares with respect to the pre-splitting baseline, and similarly for antisquares, thereby adding unwanted $K_4$ and $A_4$. We can only hope to minimize these terms.

Regarding types (4a) and (4b), we have seen in step~(III) that by taking orthogonal splittings for $\{z_i,\overline{z_i}\}$ and
$\{z_j,\overline{z_j}\}$, any additional contribution of monochromatic 4-cliques can be avoided. Indeed, the Fourier coefficients $\hat{q}_{z_i}(k)$ and $\hat{q}_{z_j}(k)$ are nonzero for different values of~$k$, other than for $k=0$. 

Regarding type (4d), its contribution is unavoidable, as long as one splits the weight of~$z_i$. Indeed, if the splitting of $\{z_i,\overline{z_i}\}$ depends on the subgroup $k^{\perp}$, then we obtain the term $(1-\alpha)^4$, because $\hat{q}_{z_i}(k)$ is the bias of the splitting. However, 3-cycles are more dominant than 4-cycles, so the increase of antisquares, and thereby $A_4$, for quadruples of this type is an unavoidable necessity. Any additional splitting according to other group factors would only increase it further. 

Regarding type (4e), again we have to absorb a small increase in antisquares due to the splitting $q(w,h)$ of the original weight $\beta$ of the generator~$w$. The dependence of this splitting on $h \in \mathbb{Z}_2^d$ is more complicated, as discussed in step~(IV) above and demonstrated by the last row of the table in \cref{w1536}. Still, the effect of splitting $w$ with maximal correlation to all $z_i$ is of greater order of magnitude, and the variance in the contribution of this type is relatively minor. 

In conclusion, there is no reason to look for further improvements in quadruples of the types (4a), (4b), (4d), and (4e) containing 4-cycles. 

We note that this behavior of 4-cycles is closely related to a well-known property of quasirandom graphs~\cite{thomason1987pseudo, chung1989quasi}, which are known to contain the minimal proportion of squares~($C_4$), among all graphs with the same proportion of edges. Our setting demonstrates a bipartite variant of this principle: deviations from quasirandomness such as weight-splitting never decrease the number of squares. This phenomenon, which is a special case of Sidorenko's inequality \cite{sidorenko1993correlation}, does not depend on the splitting having any Fourier representation or algebraic structure. It follows from a repeated Cauchy-Schwarz application.
\end{itemize}

To summarize, the analysis in this section of the improved weighted graph $W_{1536}$, and in particular of the split weights $q(z_i,h)$ and $q(w,h)$, has allowed us to understand several of the leading-order effects that generally play a role in the optimization of $c_4$ in constructions of this type. In the next section, we use this understanding to demonstrate how the upper bound on the order-4 Ramsey multiplicity can be improved even further.

\section{Classification of Splitting Configurations}
\label{sec:config-splittings}

From the preceding analysis of the weighted graphs $W_{192}$ and $W_{1536}$ in \cref{sec:analysis-splittings}, the following set of properties emerges as desirable for any improved construction of this kind.
\begin{itemize}
\item 
A weighted Cayley graph is defined based on the direct product of $\mathbb{Z}_2^6 \times \mathbb{Z}_3$ with a new component, where it will be natural to take $\mathbb{Z}_2^d$.
\item
The weights of elements with first component $g \not \in S_{13}$ do not split, and are assigned $0$ or $1$ according to $g$ as in the tensorial graph $M_4 \otimes M_4 \otimes M_4 \otimes K_3$. 
\item
The weights $\alpha$ corresponding to each pair $(z_i, \overline{z_i})$ in $W_{192}$ are split according to some index-$2$ subgroup of the new group component. The splittings may be either straight or twisted.
\item 
The splittings of every two different pairs $(z_i, \overline{z_i})$ and $(z_j, \overline{z_j})$ are orthogonal, in the sense that they depend on some different direct factors of the new component. 
\item 
The weight $\beta$ corresponding to the element $w$ in $W_{192}$ is split to be as correlated as possible with all the splittings of $(z_i, \overline{z_i})$, by solving the LP problem described above.
\item 
The two weights $\gamma,\delta \in (0,1)$ resulting from the splittings are fine-tuned to locally minimize the $4$-Ramsey multiplicity of the weighted graph, which takes care of lower order effects.
\end{itemize}

An important feature of this construction scheme is that the main remaining degrees of freedom are discrete in nature. These choices are the group used for the new component, its six index-2 subgroups used for the splittings, and which of the six pairs of splittings are twisted. In the absence of conclusive guidance on these questions, we proceed by systematically examining all possible options for any $\mathbb{Z}_2^d$ component.

The splittings of the weights of $z_i$ and $\overline{z_i}$ require six different corresponding hyperplanes in the new component~$\mathbb{Z}_2^d$. Such hyperplanes are determined by the six respective perpendicular vectors $h_1,\dots,h_6 \in \mathbb{Z}_2^d \setminus \{0\}$. A~priori, there are many ways to choose such vectors. However, exploiting symmetries of the tensorial construction, of the set of special elements $S_{13}$, of vector spaces over $\mathbb{Z}_2$, as well as some observations from the preceding analysis, the search space can be considerably reduced. Specifically, one can verify the necessary details and show that the following four types of transformations preserve the resulting density of monochromatic $4$-cliques.
\begin{enumerate}
\item 
\textbf{Linear automorphisms of 
$\mathbb{Z}_2^d$:} These operations, when applied to $\{h_1,\dots,h_6\}$, just relabel the resulting weighted graph, and thus preserve all subgraph densities. Since the split weights do not depend on coordinates where all $h_i$ have a zero entry, we may assume without loss of generality that $\mathrm{span}\,\{h_1,\dots,h_6\} = \mathbb{Z}_2^d$.  
\item 
\textbf{Permuting the six vectors:}
Since all splittings use the same maximally-gapped weights $\{\gamma,1\}$ the contributions of the various quadruples are permuted accordingly. This is obvious for types of quadruples where at most one of the pairs $\{z_i,\overline{z_i}\}$ appears. It is also true for types (4a) and (4b) where $z_i,z_j$ appear, since their contribution is unaffected by orthogonal splittings. For the remaining type (5a), it turns out that for every pair $\{i,j\}$ exactly one of $z_i+z_j, z_i+\overline{z_j}$ is an edge in the tensorial construction, so its contribution of 4-cliques and 4-anticliques is preserved under the action of $S_6$ on such pairs.
\item
\textbf{Swapping $1 \leftrightarrow \gamma$ for $\{z_i,\overline{z_i}\}$:} First, suppose that $h_i$ is independent of the other five vectors. Then swapping $1$ with $\gamma$ for both $z_i$ and $\overline{z_i}$ is equivalent to relabeling the graph by applying an affine transformation, which exchanges the two half-spaces perpendicular to~$h_i$ in the second component depending on $z_i$ coordinate with respect to an appropriate basis of the first component. By the independence, only the splittings of $\{z_i,\overline{z_i}\}$ are affected. 

Even if $h_i$ is not independent, one can verify that 4-clique densities are still preserved for each type of quadruple, using a similar relabeling for \emph{some} of the four vertices. In type (5c) for example, we have $\{0,0,z_i,w\}$ in the original component, and densities are invariant under swapping $1 \leftrightarrow \gamma$ for $z_i,\overline{z_i}$ and exchanging the half-spaces only for the third vertex. 

\item
\textbf{Twisting or untwisting $\{z_i,\overline{z_i}\}$:}
Assume again that $h_i$ is independent of the rest. Swapping $1 \leftrightarrow \gamma$ only for $z_i$ and not for $\overline{z_i}$ might affect 4-clique densities, specifically in the quadruple types that contain a 3-cycle of differences $(z_i,\overline{z_i},w)$. However, for every such type the original contribution can be restored by exchanging the two halves corresponding to $h_i$ in the splitting of $w$ as well, which is the solution to the LP problem after the twist. By independence, 3-cycles involving $w$ and other split elements $z_j,\overline{z_j}$ are invariant to this swap in~$w$. 

More generally, for any linear functional $f:\mathbb{Z}_2^d \to \mathbb{Z}_2$, the 4-Ramsey density is invariant under swapping $1$ with $\gamma$ for all $z_i$ such that $f(h_i)=1$ and exchanging halves in the splitting of~$w$ according to $f$. In other words, one can swap $1 \leftrightarrow \gamma$ in the splitting of $z_i$ for any subset of $\{1,\dots,6\} $ which intersects the support of every dependency $h_{i_1}+\dots + h_{i_r} = 0$ in an even number of variables.
\end{enumerate}

Taking all the above symmetries into account, the choice of splittings can be determined by the following invariant. Consider a simple binary matroid on six elements which encodes the linear dependencies between the vectors $h_1, \dots, h_6$. Then decorate each circuit of the matroid with a \emph{twist parity} in~$\mathbb{Z}_2$, in a manner that is linear with respect to the binary cycle space. The resulting \emph{decorated matroid} is considered up to isomorphism induced by permutations of the six-element ground set. 

It is straightforward to classify all isomorphism types of simple binary six-element matroids equipped with a $\mathbb{Z}_2$-valued linear functional on their circuit spaces. There are $24$ such configurations, which are listed in \cref{tab:placeholder}, together with the Ramsey multiplicity of order $4$ for each one of the resulting weighted Cayley graphs. These are based on fixed $\gamma,\beta$ as further fine-tuning typically achieves an improvement smaller than $10^{-10}$. The weighted graph $W_{1536}$ from \cref{w1536}, for example, is represented by the matroid whose circuits are generated by $\{123^t, 145, 246\}$. This means that the vectors $h_1,\dots,h_6$ defining the six splittings satisfy $h_1+h_2+h_3 = h_1 + h_4 + h_5 = h_2 + h_4 + h_6 = 0$. One compatible choice for the twist parity function would assign a twisted splitting only for the pair $\{z_3,\overline{z_3}\}$. 

\begin{table}[]
\centering
\begin{tabular}{||c l c||} 
\hline
\textbf{rank} & \textbf{circuits} & \textbf{4-multiplicity} \\ [0.5ex] 
\hline\hline
$6$ & $\varnothing$ & $0.030138891392$ \\ 
$5$ & $123$ & $0.030138891391$ \\  
$5$ & $123^t$ & $0.030138891599$ \\  
$5$ & $1234$ & $0.030138898806$ \\  
$5$ & $1234^t$ & $0.030138885817$ \\  
$5$ & $12345$ & $0.030138892286$ \\  
$5$ & $12345^t$ & $0.030138891393$ \\  
$5$ & $123456$ & $0.030138879509$ \\  
$5$ & $123456^t$ & $0.030138911742$ \\  
$4$ & $123$, $145$ & $0.030138898854$ \\  
$4$ & $123^t$, $145$ & $0.030138886047$ \\  
$4$ & $123^t$, $145^t$ & $0.030138899491$ \\  
\hline
\end{tabular}
~~~
\begin{tabular}{||c l c||} 
\hline
\textbf{rank} & \textbf{circuits} & \textbf{4-multiplicity} \\ [0.5ex] 
\hline\hline
$4$ & $123$, $1456$ & $0.030138899024$ \\  
$4$ & $123$, $1456^t$ & $0.030138886538$ \\  
$4$ & $123^t$, $1456$ & $0.030138899008$ \\  
$4$ & $123^t$, $1456^t$ & $0.030138890297$ \\  
$4$ & $1234$, $1256$ & $0.030138911949$ \\  
$4$ & $1234^t$, $1256$ & $0.030138888632$ \\  
$4$ & $123$, $456$ & $0.030138878153$ \\  
$4$ & $123^t$, $456$ & $0.030138911780$ \\  
$4$ & $123^t$, $456^t$ & $0.030138892138$ \\  
$3$ & $123$, $145$, $246$ & $0.030138912652$ \\  
$3$ & $123^t$, $145$, $246$ & $0.030138889235$ \\  
$3$ & $123^t$, $145^t$, $246^t$ & $0.030138914528$ \\
\hline
\end{tabular}
\captionsetup{width=0.85\linewidth}
\caption{Representatives for isomorphism classes of simple binary six-element twist-decorated matroids, specified by a generating set of circuits where $t$ denotes odd twist parity, and the 4-Ramsey multiplicity of the weighted Cayley graphs obtained by the corresponding splitting of~$W_{192}$, rounded to 12 decimal places}
\label{tab:placeholder}
\end{table}

The best construction is achieved from another matroid, of rank $4$, with two disjoint untwisted 3-element circuits, represented as $\{123, 456\}$. We end this section by stating this final construction, that with optimized fine-tuned parameters achieves our best upper bound on~$c_4$, as stated in \cref{main}.
Recall from previous constructions the Cayley graph representation $H_1 = C(\mathbb{Z}^6_2 \times \mathbb{Z}_3, S_1)$ for the tensor product $H_1 = M_4 \otimes M_4 \otimes M_4 \otimes K_3$ where each $M_4$ is represented by $C(\mathbb{Z}^2_2, \{(1,1)\})$ as in \cref{m4}, and the $13$ special generators from \cref{def:13zw}. An explicit definition of the construction with optimized constants is summarized in the following proposition.

\begin{samepage}
\begin{prop}
\label{w3072}
The weighted Cayley graph $W_{3072} = ((\mathbb{Z}_2^6 \times \mathbb{Z}_3) \times \mathbb{Z}_2^4, r)$, 
with the weight function   $r(g,h)$ for $g \in \mathbb{Z}_2^6 \times \mathbb{Z}_3$ and $h = (h_1,h_2,h_3,h_4) \in \mathbb{Z}_2^4$, given by 
$$ r(z_i,h) \;=\; r(\overline{z_i},h) \;=\; \begin{cases} \gamma \;\;\;\; & \begin{cases}
(i=1, h_1=0) \text{ or } (i=2, h_2=0) \text{ or } (i=3, h_1=h_2) \text{ or} \\
(i=4, h_3=0) \text{ or } (i=5, h_4=0) \text{ or } (i=6, h_3=h_4)
\end{cases} \\ 1 & \text{else} \end{cases} 
$$
$$ r(w,h) \;=\; \begin{cases} 0 & h_1=h_2=0 \text{ or } h_3=h_4=0 \\ \delta' & \text{else} \end{cases} $$
and for other values of $g$
$$ r(g,h) \;=\; \mathbbm{1}[g \in S_1] $$ where
$$ \gamma \;\approx\; 0.55833, \;\;\;\; \delta' \;\approx\;  0.95311 $$
yields the upper bound
$$ c_4 \;\leq\; c_4(W_{3072})\;<\; 0.030138877993 $$
\end{prop}
\end{samepage}

Once again as in \cref{w192}, the constants $(\gamma,\delta')$ are algebraic and computable to arbitrary precision by minimizing the bivariate polynomial which expresses $3072^3 \cdot c_4(W_{3072})$:
\begin{align*}
P_{3072}(\gamma,\delta) \;=\; & 5184\gamma^4\delta^2 - 27648\gamma^4\delta - 20736\gamma^3\delta^2 + 350208\gamma^4 + 442368\gamma^3\delta + 88128\gamma^2\delta^2 + 1323\delta^4 \\& - 2482176\gamma^3 - 165888\gamma^2\delta - 41472\gamma\delta^2 - 11664\delta^3 + 59830272\gamma^2 + 7409664\gamma\delta \\& + 1065312\delta^2 - 72032256\gamma - 6165504\delta + 896673792
\end{align*}

\section{The Ramsey Multiplicity of Order 5}
\label{sec:5-mult}

In this section, we describe how the ideas used in the previous sections for bounding $c_4$ let us improve the bound on~$c_5$. We constructed an explicit weighted graph along similar lines. First, we performed a greedy search over weighted Cayley graphs starting from various tensor products of small graphs. Across several such experiments, the most productive search started from the tensor product, which already appeared in Thomason's work~\cite{thomason1997graph}: 
$$ H_{256} \;=\; M_4 \otimes M_4 \otimes M_4 \otimes K_4  $$
This initial tensor product yielded the initial upper bound $c_5 \leq c_5(H_{256}) < 0.001779$, and the greedy algorithm significantly improved it, producing a weighted Cayley graph $W'_{256}$ in $\mathbb{Z}_2^8$ such that $c_5 \leq c_5(W'_{256}) < 0.00165161$. The resulting $W'_{256}$ differed from $H_{256}$ in $33$ generators:\begin{align*}
& A \;=\; \{
00000001,
00000010,
00000011
\} \\
& B \;=\; \{
10000001,
01000001,
00100010,
00010010,
00001011,
00000111
\} \\
& C_{01} \;=\; \{
00010110,
00010111,
00011010,
00011011,
00100110,
00100111,
00101010,
00101011
\} \\
& C_{10} \;=\; \{
01000101,
01000111,
01001001,
01001011,
10000101,
10000111,
10001001,
10001011
\} \\
& C_{11} \;=\; \{
01010001,
01010010,
01100001,
01100010,
10010001,
10010010,
10100001,
10100010
\}
\end{align*}
The corresponding weights in $W'_{256}$ were
$w_A \approx 0.7570$, $w_B \approx 0.6152$, and 
$w_C \approx 0.9027$.

These sets of special generators are rather symmetric similarly to those used for $c_4$, and  we made preliminary attempts to further improve the construction by splitting in a similar fashion. Without trying to take it to the limit, we demonstrate how some splittings of these generators according to an additional factor of $\mathbb{Z}_2^2$ improve the bound on~$c_5$. Concisely, let the weighted Cayley graph $W'_{1024}$ be obtained from $W'_{256}$ by splitting the weights of the three elements of $A$ into $(1,1,w'_A,w'_A)$, $(1,w'_A,1,w'_A)$ and $(1,w'_A,w'_A,1)$ respectively, and the $24$ elements of $C_{01}$, $C_{10}$, and $C_{11}$ into $(1,1,w'_C,w'_C)$, $(1,w'_C,1,w'_C)$ and $(1,w'_C,w'_C,1)$ respectively, where $w'_X \approx 2w_X-1$ and $w_B$ as before. These particular splittings yielded the upper bound $c_5 \leq c_5(W'_{1024}) < 0.001651587$, stated in \cref{main5}.  

This is the currently best known upper bound, and it is quite lower than the previous one $c_5 < 0.001720$ by Thomason~\cite{thomason1997graph}, and the recent improvement $c_5 < 0.001708$ by Parczyk et~al.~\cite{parczyk2024new}. It is interesting to note that the initial group $\mathbb{Z}_2^{8}$ used for $c_5$ is different from the one used for the aforementioned previously best-known constructions for $c_5$, which was the same group $\mathbb{Z}_2^6 \times \mathbb{Z}_3$ we used for $c_4$. 
It would be interesting to test other tensor products in larger groups, or split this one by larger factors. An acceleration similar to that described in \cref{speed} for $c_4$ could also be useful for $c_5$. Unlike the situation for~$c_4$ where we performed more extensive searches, our methods appear capable of producing further improvements for $c_5$ with reasonable additional effort.

\section{Further Discussion}
\label{discussion}

Despite decades of work, we are still far from a full understanding of the Ramsey multiplicity problem. Even the seemingly simple case of $c_4$ remains elusive: we do not know for sure what the extremal constructions look like, and whether their structure falls into the framework used in this work and the previous ones. Here, we discuss various aspects of this question, and then mention several related ones and generalizations.

Parczyk et al.~\cite{parczyk2024new} suggest in their recent work that extremal constructions may be blow-ups of a finite graph. However, our findings in this work offer additional possibilities, such as random constructions based on \emph{weighted} graphs. Moreover, it is not even completely clear that one finite weighted graph would suffice. It might be the case that some sequence of small perturbations is needed, such as the iterated blow-up constructions previously considered by Even-Zohar and Linial~\cite{even2015note}. The general type and complexity of an extremal construction for $c_4$ is still an open question. However, unlike previous works on this question, this one proposes a \emph{possible} answer, which does not seem to be improvable just by further pursuing the same methods, or by increasing the amount of computational effort.

One argument in favor of our approach is that essentially it is strikingly similar to \emph{all} previous best results on this question so far. Indeed, our constructions are obtained by changing and splitting $13$ weights in the tensor product $M_4 \otimes M_4 \otimes M_4 \otimes K_3$, which is in some sense in between Thomason's graphs: $M_4 \otimes M_4 \otimes M_4 \otimes K_4 \cong M_4 \otimes K_4 \otimes K_4 \otimes K_4$ and its improved version $M_4 \otimes K_4 \otimes K_3 \otimes K_3$ \cite{thomason1997graph}. The latter is also very close to $M_4 \otimes K_4 \otimes (K_3 \otimes K_3)^{\odot n}$ by Even-Zohar and Linial \cite{even2015note}. In fact, this kind of constructions also arose from quite different approaches, such as Thomason's orthogonal geometries \cite{thomason1989disproof}, general search on Cayley graphs \cite{parczyk2024new}. Also the symmetric-difference construction by Franek and R\"odl \cite{franek19932} is in fact a small perturbation of Thomason's tensor graph, as explained in \cite{even2015note}. Thus, the construction in \cref{w3072} may plausibly be optimal, as it belongs to a family of constructions that contains all previous best ones. 

From a different angle, one may ask whether \cref{w3072} gives the best upper bound on the number of monochromatic 4-cliques among a class of graphs that satisfy a certain condition. We believe that it is the best among all weighted Cayley graphs on Abelian groups, based on the extensive search by \cite{parczyk2024new}, and our further search and insights discussed in this paper. In the most narrow sense, we certainly know it is optimal within orthogonal $\mathbb{Z}_2^d$-splittings of~$W_{192}$, of the type discussed in \cref{sec:analysis-splittings} and \cref{sec:config-splittings}. Also, we do not expect splitting by other group factors or  non-orthogonal splittings to 
improve upon it. More broadly, general weighted Cayley graphs on non-Abelian groups have not been as exhausted as Abelian ones, and wider classes of weighted graphs to consider are all vertex-transitive ones, or all regular ones. It seems plausible, albeit presently unjustified, that extremal constructions for the Ramsey $t$-multiplicity problem should admit some degree of symmetry and structure.

Other variants of the Ramsey multiplicity problem involve certain symmetries between edges and non-edges. We note that our construction $W_{3072}$ is not invariant to taking the complement graph, does not have edge-density~$\tfrac{1}{2}$, nor does it have equal densities of $K_4$ and~$A_4$. Currently the best known construction under these symmetry constraints is the one in \cite{even2015note}. It is not clear if the symmetrically-posed question on the Ramsey multiplicity~$c_t$ should be answered by graphs with these properties or not.

Some unexplained phenomena arise from the way we derived the improved constructions for $c_4$ and~$c_5$. Specifically, why are they so close to tensor products of small graphs? This seems to be a general phenomenon, demonstrated also for inducibility problems in \cite{even2015note} and \cref{ind}. Moreover, the greedy algorithm starting from these tensor products converges quite efficiently to the right weighted graph. We experimented to some extent with more robust randomized local search methods, such as Simulated Annealing and Tabu \cite{parczyk2024new}, but found no improvement over the most naive greedy approach.

Regarding the  \emph{lower} bound on $c_4$, the best known one is obtained via the flag algebra method, which, although powerful, usually does not provide tight bounds in lack of a simple extremal construction. As often done in other problems in extremal combinatorics, it would be interesting to establish better bounds under  additional structural assumptions. One intriguing direction is to refine the flag algebra bounds on $c_4$ using hypotheses informed by our work, such as assuming that the extremal construction has certain symmetries, or is close to a tensor product of a specific form.

Broadening the discussion from the prototypical Ramsey multiplicity case $c_4$ to the general case $c_t$ for $t \geq  4$, we anticipate that our approach extends to larger values of $t$ as well. In \cref{sec:5-mult}, we have demonstrated that ideas developed for $c_4$ already yield a significant improvement for $c_5$ beyond previous works, and more computational efforts are expected to optimize it within this approach. A similar treatment of $c_6$ does not seem completely out of reach. For \emph{general}~$t$, we believe that Thomason's upper bounds can be improved by re-weighting certain subsets of the Cayley generators in his construction~$T_t$. Some preliminary experiments identify a specific Cayley generator whose modification reduces the density of monochromatic $t$-cliques. However, the calculations become rapidly more complex as $t$ increases, and have not yet been done for general~$t$.

Finally, we expect that our approach to finding constructions for the Ramsey multiplicity $c_4$, and $c_t$ in general, may inspire progress on the numerous generalizations of this classical extremal problem and other related questions, as briefly mentioned in the introduction to this paper. One such generalization in the literature  is to the \emph{multicolor} setting, extending Goodman’s theorem on monochromatic triangles to the cases of three and four colors \cite{cummings2013monochromatic, kiem2023four}. Another related notion, which has received quite a bit of interest is that of \emph{common graphs}, discussed for example in \cite{burr1980ramsey,sidorenko1989cycles,sidorenko1996randomness,jagger1996multiplicities,fox2008there,hatami2012non,grzesik2022tripartite,kral2022non}. These are defined as graphs whose monochromatic density in any 2-coloring of $K_n$ is asymptotically at least as expected in a random coloring, and our methods may be relevant to finding new examples for uncommon graphs. Also relevant is the question of \emph{inducibility}, the asymptotic maximum proportion of induced copies of a specific graph as the number of vertices goes to infinity -- see \cref{ind} for a proof of concept, with some details and references on this question. Parczyk et al.~\cite {parczyk2024new} also considered the \emph{off-diagonal} Ramsey multiplicity, minimizing a combination of the proportions of cliques of size $t$ and anti-cliques of size $r$, and resolved the cases $(3,4)$ and $(3,5)$. A~similar relevant problem, raised by Erd\H{o}s \cite{erdos1962number}, concerns minimizing the proportion of anti-cliques of size $r$ among all $t$-clique free graphs, as the number of vertices go to infinity, see \cite{lorden1962blue,nikiforov2001minimum,das2013problem,pikhurko2013minimum,pikhurko2019strong,sawin2021improved,parczyk2024new}. Lastly, the Ramsey multiplicity problem has natural analogues for \emph{other combinatorial structures} rather than graphs. For example, transitive subtournaments are settled in \cite{coregliano2017density}, and other structures such as hypergraphs seem to be quite interesting and not much explored.

A~typical situation in such extremal problems in general is that it is apriori unclear what an extremal construction could look like. How complex can it be? Is it a ``blow-up'' of a finite instance? Does it involve randomness? Does it have an iterative, fractal-like recipe? How to find it or approach it? We hope that our progress on the archetypal case of the Ramsey multiplicity $c_4$ would shed some light on diverse extremal problems such as the above ones. 

{
\bibliographystyle{alpha}
\bibliography{sample}
}

\newpage
\appendix

\section{Computations}

\lstset{
    language=Python,
    basicstyle=\ttfamily\footnotesize,
    keywordstyle=\color{blue},
    commentstyle=\color{gray},
    stringstyle=\color{red},
    numbers=left,
    numberstyle=\tiny,
    stepnumber=1,
    numbersep=8pt,
    showstringspaces=false,
    breaklines=true,
    frame=single,
    xleftmargin=0cm,
    xrightmargin=0cm,
    tabsize=4
}

Below we provide the computation of the Ramsey multiplicity~$c_4$. The computation for $c_5$ is similar. The following output includes the six main constructions mentioned in the paper:

\medskip
\noindent\fbox{\parbox{\dimexpr\linewidth-2\fboxsep-2\fboxrule\relax}{\ttfamily
PRODUCT~      0.030644169560 \\
PPSS192~      0.030268209952 \\
PPSS768~      0.030144857036 \\
W192~~~~      0.030138977290 \\
W1536~~~      0.030138889235 \\
W3072~~~      0.030138877992
}}
\medskip

\noindent
These rounded floating-point bounds are produced by the following SageMath 10.7 code. The computation takes 7 minutes on an office~PC. Exact rational versions of these bounds can be obtained by replacing ``dtype=float'' with ``dtype=Rational'' in the last line.

\medskip
\begin{lstlisting}[label={list:code}]
import numpy as np

# calculate #K4+#A4 from adjacency matrix of vertex-transitive graph
def count_K4_sym(A, x = 0):
    nx = np.newaxis
    c = sum([sum(A[x:x+1, i,  nx, nx] * \
                 A[nx,    i,  :,  nx] * \
                 A[nx,    nx, :,  : ] * \
                 A[x:x+1, nx, :,  nx] * \
                 A[x:x+1, nx, nx, : ] * \
                 A[nx,    i,  nx, : ]) + 
             sum((1 - A[x:x+1, i,  nx, nx]) * \
                 (1 - A[nx,    i,  :,  nx]) * \
                 (1 - A[nx,    nx, :,  : ]) * \
                 (1 - A[x:x+1, nx, :,  nx]) * \
                 (1 - A[x:x+1, nx, nx, : ]) * \
                 (1 - A[nx,    i,  nx, : ]))
             for i in range(len(A))])
    return c / len(A)**3

# Cayley generators (in binary) of the graph H1 = M4xM4xM4xK3 
M4M4M4K3 = [Integer(((x & 0b00000011) == 0b00000011) ^^
                    ((x & 0b00001100) == 0b00001100) ^^
                    ((x & 0b00110000) == 0b00110000) ^^
                    ((x & 0b11000000) != 0b00000000)) 
            for x in range(2^8)]

# calculate #K4+#A4 from (Z_2)^k-splittings of W192 
def count_K4_weighted_cayley_192m(T = {}, dtype = float):
    m = len(list(T.values())[0]) if T else 1
    cayley = np.array(M4M4M4K3, dtype = dtype).repeat(m)
    for z,row in T.items():
        cayley[z*m:(z+1)*m] = row
    A = np.array([[cayley[x^^y] 
                   for x in range(192*m)] 
                  for y in range(192*m)], dtype = dtype)
    return count_K4_sym(A)

# Splittings Library
PRODUCT = {}

PPSS192 = {0b001101 : [0],
           0b001110 : [0],
           0b000011 : [0]}

PPSS768 = {0b011011 : [0,1,1,1],     0b101011 : [0,1,1,1],     0b000011 : [1,1,0,1],
           0b000111 : [1,1,1,0],     0b001100 : [0,1,1,1],     0b001101 : [0,1,1,1],
           0b101110 : [0,1,1,1],     0b011110 : [0,1,1,1],     0b110101 : [0,1,0,1],
           0b111001 : [1,1,0,1],     0b111000 : [1,1,0,1],     0b110010 : [1,0,1,1],
          }

# Weighted Cayley 192
alpha = 779180833/1000000000
beta  = 534265188/1000000000
W192 = {0b001101 : [alpha],     0b110010 : [alpha],          # z1, z1+w
        0b001110 : [alpha],     0b110001 : [alpha],          # z2, z2+w
        0b000111 : [alpha],     0b111000 : [alpha],          # z3, z3+w
        0b001011 : [alpha],     0b110100 : [alpha],          # z4, z4+w
        0b010011 : [alpha],     0b101100 : [alpha],          # z5, z5+w
        0b100011 : [alpha],     0b011100 : [alpha],          # z6, z6+w        
        0b111111 : [beta]}                                   # w

# Weighted Cayley 1536
gamma = c = 5585/10000
delta = d = 6390/10000
W1536 = {0b001101 : [c,c,1,1,c,c,1,1],   # z1
         0b110010 : [c,c,1,1,c,c,1,1],   # z1+w
         0b001110 : [1,c,1,c,c,1,c,1],   # z2
         0b110001 : [1,c,1,c,c,1,c,1],   # z2+w
         0b000111 : [c,c,c,c,1,1,1,1],   # z3
         0b111000 : [c,c,c,c,1,1,1,1],   # z3+w
         0b001011 : [1,c,c,1,c,1,1,c],   # z4
         0b110100 : [c,1,1,c,1,c,c,1],   # z4+w    
         0b010011 : [1,c,1,c,1,c,1,c],   # z5
         0b101100 : [1,c,1,c,1,c,1,c],   # z5+w
         0b100011 : [c,c,1,1,1,1,c,c],   # z6
         0b011100 : [c,c,1,1,1,1,c,c],   # z6+w        
         0b111111 : [0,0,0,1,d,1,1,d]}   # w

# Weighted Cayley 3072
gamma     = c = 558335920/1000000000
delta_tag = D = 953111123/1000000000
W3072 = {0b001101 : [c,1,c,1,c,1,c,1,c,1,c,1,c,1,c,1],   # z1
         0b110010 : [c,1,c,1,c,1,c,1,c,1,c,1,c,1,c,1],   # z1+w
         0b001110 : [c,c,1,1,c,c,1,1,c,c,1,1,c,c,1,1],   # z2
         0b110001 : [c,c,1,1,c,c,1,1,c,c,1,1,c,c,1,1],   # z2+w
         0b000111 : [c,1,1,c,c,1,1,c,c,1,1,c,c,1,1,c],   # z3
         0b111000 : [c,1,1,c,c,1,1,c,c,1,1,c,c,1,1,c],   # z3+w
         0b001011 : [c,c,c,c,1,1,1,1,c,c,c,c,1,1,1,1],   # z4
         0b110100 : [c,c,c,c,1,1,1,1,c,c,c,c,1,1,1,1],   # z4+w
         0b010011 : [c,c,c,c,c,c,c,c,1,1,1,1,1,1,1,1],   # z5
         0b101100 : [c,c,c,c,c,c,c,c,1,1,1,1,1,1,1,1],   # z5+w
         0b100011 : [c,c,c,c,1,1,1,1,1,1,1,1,c,c,c,c],   # z6
         0b011100 : [c,c,c,c,1,1,1,1,1,1,1,1,c,c,c,c],   # z6+w      
         0b111111 : [0,0,0,0,0,D,D,D,0,D,D,D,0,D,D,D]}   # w

for T in ["PRODUCT","PPSS192","PPSS768","W192","W1536","W3072"]:
    print(T.ljust(12), '%.12f' % count_K4_weighted_cayley_192m(eval(T), dtype = float))
\end{lstlisting}

\end{document}